\documentclass[11pt,a4paper]{amsart}
\usepackage[applemac]{inputenc}
\usepackage[T1]{fontenc}
\usepackage[english]{babel}
\usepackage{amsmath, amsthm, amssymb}
\usepackage[colorlinks=true, linkcolor=blue, citecolor=blue, urlcolor=blue]{hyperref}
\hypersetup{pdftitle={K\"ahler Hyperbolic Models of Surfaces}, pdfauthor={Francesco Bei, Simone Diverio, Stefano Trapani}}
\numberwithin{equation}{section}

\makeatletter
\@namedef{subjclassname@2020}{\textup{2020} Mathematics Subject Classification}
\makeatother

\theoremstyle{plain}
\newtheorem{thm}{Theorem}[section]
\newtheorem{cor}[thm]{Corollary}
\newtheorem{bigthm}{Theorem}

\newtheorem{lem}[thm]{Lemma}
\newtheorem{prop}[thm]{Proposition}
\newtheorem{quest}[thm]{Question}

\theoremstyle{remark}
\newtheorem{rem}[thm]{Remark}
\newtheorem{ex}[thm]{Example}

\theoremstyle{definition}
\newtheorem{defn}[thm]{Definition}

\begin{document}

\title[K\"ahler hyperbolic models of surfaces]{K\"ahler Hyperbolic Models of Surfaces}

\author{Francesco Bei}
\author{Simone Diverio}
\address{Francesco Bei, Simone Diverio \newline
Dipartimento di Matematica Guido Castelnuovo, SAPIENZA Universit\`a di Roma, Piazzale Aldo Moro 5, I-00185 Roma}
\email{francesco.bei@uniroma1.it}
\email{simone.diverio@uniroma1.it}

\author{Stefano Trapani}
\address{Stefano Trapani \newline
Universit\`a di Roma ``Tor Vergata'', Via della Ricerca Scientifica 1, I-00133 Roma}
\email{trapani@mat.uniroma2.it}

\keywords{K\"ahler hyperbolicity, weakly K\"ahler hyperbolic surfaces, K\"ahler hyperbolic model, degeneracy set, canonical model, Kobayashi hyperbolicity, normal surface singularities, K\"ahler spaces}
\subjclass[2020]{Primary: 32Q45; Secondary: 14J29, 32J15, 32J27, 32S25, 32C15}
\thanks{The first- and second-named authors are partially supported by the Sapienza Ateneo 2025 project ALGEANT ``Algebro-geometric, analytic, and topological aspects of real and complex varieties'' (CUP B83C26001140005). The first- and third-named authors are partially supported by INdAM-GNSAGA, ``Gruppo Nazionale per le Strutture Algebriche, Geometriche e le loro Applicazioni'' of the Istituto Nazionale di Alta Matematica ``Francesco Severi''. The third-named author is also partially supported by the PRIN 2017 project ``Real and complex manifolds: topology, geometry and holomorphic dynamics'' (n.~2017JZ2SW5) and by the MUR Excellence Department Project 2023--27 awarded to the Dipartimento di Matematica, Universit\`a di Roma ``Tor Vergata'' (CUP E83C23000330006).}
\date{\today}

\begin{abstract}
We show that every bimeromorphic class of weakly K\"ahler hyperbolic surfaces contains a unique distinguished normal surface, its K\"ahler hyperbolic model, obtained by contracting the degeneracy set of any smooth surface of the class. This is the analogue, for weak K\"ahler hyperbolicity, of the canonical model of a surface of general type, of which it is a further contraction.

The K\"ahler hyperbolic model is Kobayashi hyperbolic, its canonical divisor is ample in the sense of Mumford, and it is characterized by a universal property; it is smooth precisely when the class contains a K\"ahler hyperbolic surface.

We then discuss whether the model is a K\"ahler space, which we prove under additional assumptions on its singularities, and we show by examples that the degeneracy set can be a smooth curve of arbitrary genus at least two.
\end{abstract}

\maketitle

\setcounter{tocdepth}{2}
\tableofcontents

\section{Introduction}

In his seminal paper \cite{Gromov}, Gromov introduced the notion of \emph{K\"ahler hyperbolic} manifold: a compact K\"ahler manifold carrying a K\"ahler form whose pullback to the universal cover has a bounded primitive. Such manifolds are projective, Kobayashi hyperbolic, and have ample canonical bundle, see \textsl{e.g.} \cite[Subsection 2.3]{BDET}.

As pointed out by Koll\'ar, see the introduction of \cite{BCDT}, this notion is not natural from the bimeromorphic point of view, since it depends on the model chosen: for instance, the blow-up of a K\"ahler hyperbolic manifold at a point contains a rational curve, hence it is no longer K\"ahler hyperbolic.

A bimeromorphic variant was introduced in \cite{BDET}. A compact K\"ahler manifold $X$ is \emph{weakly K\"ahler hyperbolic} if the cone $\mathcal{W}_X \subset H^{1,1}(X, \mathbb{R})$ of the nef and big classes which are \emph{hyperbolic} --- \textsl{i.e.} which can be represented by a smooth closed form whose pullback to the universal cover has a bounded primitive --- is not empty. Weakly K\"ahler hyperbolic manifolds are projective and of general type \cite[Theorem 4.1]{BDET}, and weak K\"ahler hyperbolicity is invariant under bimeromorphic maps \cite[Corollary 1.2]{BCDT}.

The failure of $X$ to be K\"ahler hyperbolic is measured by its \emph{degeneracy set}
$$ Z_X = \bigcap_{[\theta] \in \mathcal{W}_X} \mathrm{Null}([\theta]), $$
where $\mathrm{Null}$ denotes the null locus of a nef class (see Section \ref{sec:degeneracy}). It is a proper analytic subset of $X$ which is empty if and only if $X$ is K\"ahler hyperbolic, and which contains the image of every entire curve in $X$ \cite[Theorem 4.4]{BDET}.

It is then natural to ask, as in \cite[Question 1.5]{BCDT}, whether every bimeromorphic class of weakly K\"ahler hyperbolic manifolds contains a distinguished, possibly singular, model which plays the role of a K\"ahler hyperbolic manifold.

The aim of this paper is to show that for surfaces this is indeed the case, in close analogy with the theory of the canonical model of a surface of general type.

Our results are proved in the body of the paper as several separate statements. For the reader's convenience, we collect them here by theme in Theorems \ref{thm:A}--\ref{thm:E}, each of which is followed by the precise references.

\medskip

Let us begin by recalling the picture for surfaces of general type. Let $X$ be a smooth compact complex surface of general type. Its bimeromorphic class contains two distinguished models, see \textsl{e.g.} \cite{BHPV}.

The first one is the minimal model $X_{\min}$, obtained from $X$ by successively contracting the $(-1)$-curves: it is the unique smooth surface of the class whose canonical bundle is nef.

The second one is the canonical model $X_{\mathrm{can}}$: the canonical class of $X_{\min}$ is nef and big, its null locus is the union of the $(-2)$-curves of $X_{\min}$, and $X_{\mathrm{can}}$ is the normal surface obtained by contracting them. It is the unique normal surface of the class with at worst rational double points and ample canonical divisor.

Both conditions are needed for uniqueness: if no restriction is imposed on the singularities, a bimeromorphic class may contain several normal surfaces with ample canonical divisor, see Remark \ref{rem:further_contractions} for an example.

Let now $X$ be a smooth weakly K\"ahler hyperbolic surface. In the above picture, the role of the canonical class is played by the classes of $\mathcal{W}_X$, and the role of the $(-1)$- and $(-2)$-curves by the degeneracy set $Z_X$, which is the common null locus of these classes.

\begin{bigthm}\label{thm:A}
Let $X$ be a smooth weakly K\"ahler hyperbolic surface.
\begin{enumerate}
\item The degeneracy set $Z_X$ is a (possibly empty) curve, whose irreducible components have negative definite intersection matrix. Hence there exists a bimeromorphic morphism $\pi_X \colon X \to S_X$ onto a compact normal surface such that $\mathrm{Exc}(\pi_X) = Z_X$.
\item If $Y$ is a smooth compact complex surface and $\mu \colon Y \to S_X$ is a bimeromorphic morphism, then $Y$ is weakly K\"ahler hyperbolic and $\mathrm{Exc}(\mu) = Z_Y$. Moreover, $S_Y \simeq S_X$ for every smooth compact complex surface $Y$ bimeromorphic to $X$.
\item The surface $S_X$ is smooth if and only if the bimeromorphic class of $X$ contains a K\"ahler hyperbolic surface in the sense of Gromov. In this case, such a surface is unique up to isomorphism, and it coincides both with $S_X$ and with the minimal model of the class.
\end{enumerate}
\end{bigthm}

See Lemma \ref{lem:negdef}, Proposition \ref{prop:main_rigidity}, Proposition \ref{prop:gromov_compat}, Theorem \ref{thm:existence_uniqueness} and the discussion following it.

We call $S_X$ the \emph{K\"ahler hyperbolic model} of $X$, or of its bimeromorphic class (Definition \ref{def:KH_model}). Thus every bimeromorphic class of weakly K\"ahler hyperbolic surfaces contains exactly one K\"ahler hyperbolic model, and this model is a K\"ahler hyperbolic surface precisely when the class contains one.

The degeneracy set of a weakly K\"ahler hyperbolic surface contains all its rational and elliptic curves \cite[Proposition 4.10]{BDET}, in particular its $(-1)$- and $(-2)$-curves. Since $S_X \simeq S_{X_{\min}}$ by Theorem \ref{thm:A} (2), the three models are related by bimeromorphic morphisms
$$ X \to X_{\min} \to X_{\mathrm{can}} \to S_X, $$
and $S_X \simeq X_{\mathrm{can}}$ if and only if the degeneracy set of $X_{\min}$ consists of $(-2)$-curves only, see Remark \ref{rem:canonical_model}.

In general $S_X$ is more singular than the canonical model: besides elliptic curves and cycles of rational curves, the degeneracy set may contain curves of arbitrary genus, see Theorem \ref{thm:E} below.

\medskip

We stress that the K\"ahler hyperbolic model is defined by a bimeromorphic construction, and that we do not regard it as a notion of K\"ahler hyperbolicity for singular spaces: we do not claim that $S_X$ is a singular K\"ahler hyperbolic variety, whatever this may mean, and we do not aim at developing such a notion in this paper. The search for it, in arbitrary dimension, and its relation with the models studied here will be the subject of a forthcoming work.

The name is nevertheless justified, besides Theorem \ref{thm:A} (3), by the fact that the K\"ahler hyperbolic model shares some of the main features of K\"ahler hyperbolic manifolds recalled at the beginning, in the same way as the canonical model is the model on which the canonical divisor becomes ample.

\begin{bigthm}\label{thm:B}
Let $S$ be a K\"ahler hyperbolic model, and let $\pi \colon X \to S$ be its minimal resolution.
\begin{enumerate}
\item The surface $S$ is Kobayashi hyperbolic.
\item The canonical divisor $K_S$ is ample in the sense of Mumford: the Mumford pullback $\pi^* K_S$ is a nef and big $\mathbb{Q}$-divisor class on $X$, whose null locus is exactly $Z_X = \mathrm{Exc}(\pi)$.
\item If $S$ is $\mathbb{Q}$-Gorenstein, then $K_S$ is an ample $\mathbb{Q}$-Cartier divisor. In particular, $S$ is projective.
\end{enumerate}
\end{bigthm}

See Proposition \ref{prop:kobayashi}, Theorem \ref{thm:mumford_ample} and Corollary \ref{cor:QGorenstein}.

These properties alone do not single out the K\"ahler hyperbolic model: they are shared by all its further contractions, see Remark \ref{rem:further_contractions}. What distinguishes the model among them is the following universal property, which is perhaps its most relevant feature.

Let us say that a compact normal surface $S$, bimeromorphic to a smooth weakly K\"ahler hyperbolic surface, \emph{contracts degeneracy sets} if every holomorphic map $Y \to S$ from a smooth weakly K\"ahler hyperbolic surface $Y$ maps each irreducible curve of $Z_Y$ to a point.

\begin{bigthm}\label{thm:C}
Let $X$ be a smooth weakly K\"ahler hyperbolic surface.
\begin{enumerate}
\item Every holomorphic map from $X$ to a K\"ahler hyperbolic model, or to a compact K\"ahler hyperbolic manifold of arbitrary dimension, factors uniquely through $\pi_X \colon X \to S_X$. In particular, K\"ahler hyperbolic models contract degeneracy sets.
\item A compact normal surface $S$ bimeromorphic to $X$ contracts degeneracy sets if and only if there exists a bimeromorphic morphism $S_X \to S$.
\item The K\"ahler hyperbolic model $S_X$ is the unique normal surface $S$ in the bimeromorphic class of $X$ which contracts degeneracy sets and such that every bimeromorphic morphism $S' \to S$, from a normal surface $S'$ which contracts degeneracy sets, is an isomorphism.
\end{enumerate}
\end{bigthm}

See Corollary \ref{cor:functoriality} and Propositions \ref{prop:degeneracy_contracting} and \ref{prop:universal}.

In other words, among the normal surfaces of the class which contract degeneracy sets, the K\"ahler hyperbolic model is the one which dominates all the others. In general it is not the only surface of the class which contracts degeneracy sets, see Example \ref{ex:diagonal}.

\medskip

One point that we do not find entirely satisfactory concerns the K\"ahler property, for the following reason. A K\"ahler hyperbolic manifold is K\"ahler by definition, and in fact projective. We expect the K\"ahler hyperbolic model of a surface to be always projective as well, or at least a K\"ahler space; unfortunately, we are able to prove this only under additional assumptions.

\begin{bigthm}\label{thm:D}
Let $S$ be a K\"ahler hyperbolic model, and let $\pi \colon X \to S$ be its minimal resolution.
\begin{enumerate}
\item The surface $S$ is a K\"ahler space if and only if there exists a nef and big class $\beta \in H^{1,1}(X, \mathbb{R})$ with $\mathrm{Null}(\beta) = Z_X$ which is $\partial\bar\partial$-exact in a neighborhood of $Z_X$.
\item This is the case if, near each singular point of $S$, either $K_S$ is $\mathbb{Q}$-Cartier, or the singularity is nondegenerate in the sense of Fujiki (see Remark \ref{rem:obstruction_size}).
\item This is also the case if there exists a holomorphic map from $X$ to a K\"ahler space which contracts exactly the curves of $Z_X$. If moreover this K\"ahler space is projective, then so is $S$.
\end{enumerate}
\end{bigthm}

See Proposition \ref{prop:reformulation} and Corollaries \ref{cor:mixed} and \ref{cor:maps}.

Statement (1) is a reformulation of a criterion of Fujiki \cite{Fujiki1983}, and it shows where the difficulty lies. A weakly K\"ahler hyperbolic surface carries plenty of nef and big classes with null locus $Z_X$, for instance the Mumford pullback $\pi^* K_S$, but there is no reason why one of them should be $\partial\bar\partial$-exact near $Z_X$.

The obstruction is of transcendental nature: it lives in a real vector space of dimension
$$ \sum_\ell \big( 2 p_g(p_\ell) - b_1(\pi^{-1}(p_\ell)) \big), $$
where the sum is taken over the singular points $p_\ell$ of $S$, and $p_g(p_\ell)$ is the geometric genus of the singularity, see Remark \ref{rem:obstruction_size}. The nondegenerate singular points are those which do not contribute to this sum, so that at such points there is no obstruction at all; at the points where $K_S$ is $\mathbb{Q}$-Cartier, the obstruction vanishes for the class $\pi^* K_S$. What we are not able to exclude is the presence on $S$ of singular points which are at the same time degenerate and not $\mathbb{Q}$-Gorenstein.

All the examples of K\"ahler hyperbolic models we are aware of are $\mathbb{Q}$-Gorenstein, hence projective. This is the case for the Baily--Borel compactification of a ball quotient surface, which for suitable lattices is the K\"ahler hyperbolic model of its smooth toroidal compactification (Example \ref{ex:toroidal}), and for the double covers of Example \ref{ex:double_covers}, which have degenerate singularities.

We are thus led to ask whether every K\"ahler hyperbolic model is a K\"ahler space, and whether it is projective, see Questions \ref{quest:kahler} and \ref{quest:projective}.

\medskip

We finally turn to the degeneracy set itself. Even for smooth weakly K\"ahler hyperbolic manifolds, in any dimension, very little is known about the subvarieties which can occur in the degeneracy set. Surfaces are the simplest case in which this question can be investigated, and already here the answer is richer than one might expect.

\begin{bigthm}\label{thm:E}
For every integer $g \ge 2$ there exists a smooth weakly K\"ahler hyperbolic surface $X$ whose degeneracy set $Z_X$ is a smooth curve of genus $g$. Moreover, in these examples the image of $\pi_1(Z_X) \to \pi_1(X)$ is trivial, and the K\"ahler hyperbolic model $S_X$ is projective.
\end{bigthm}

See Proposition \ref{prop:genus_g}.

Recall that a subvariety of a weakly K\"ahler hyperbolic manifold which is not contained in the degeneracy set has infinite image in the fundamental group \cite[Proposition 2.26]{BDET}, and that this group is large in several respects; for instance, it is not amenable \cite[Proposition 2.7]{BDET}. Theorem \ref{thm:E} shows that a curve of arbitrary genus can nevertheless be invisible to the fundamental group of the surface, and thus be forced into the degeneracy set.

To the best of our knowledge, these are the first examples of weakly K\"ahler hyperbolic surfaces whose degeneracy set is not made up of rational and elliptic curves. Here $Z_X$ is itself a K\"ahler hyperbolic manifold, with non-amenable fundamental group: what forces it into the degeneracy set is not its intrinsic geometry, but the way it sits in $X$. In particular, these surfaces contain no entire curves, so that they are Kobayashi hyperbolic \cite[Theorem 4.4]{BDET}, and yet they are not K\"ahler hyperbolic.

The surfaces of Theorem \ref{thm:E} are double covers of the blow-up of a K\"ahler hyperbolic surface at a point, branched along a smooth ample curve; their fundamental group is computed by means of a Lefschetz type theorem of Cornalba \cite{Cornalba}. Two general criteria to decide whether a curve lies in the degeneracy set are collected in Remark \ref{rem:detecting}.

\medskip

The paper is organized as follows. In Section \ref{sec:degeneracy} we contract the degeneracy set and we prove the rigidity statement of Theorem \ref{thm:A} (2), as well as the Kobayashi hyperbolicity of the contraction, which is Theorem \ref{thm:B} (1).

Section \ref{sec:model} contains the definition of K\"ahler hyperbolic model, the proof of its existence and uniqueness, and the universal property of Theorem \ref{thm:C}.

Section \ref{sec:mumford} is devoted to the positivity of the canonical divisor, that is to Theorem \ref{thm:B} (2) and (3), and to the comparison with the canonical model.

Finally, in Section \ref{sec:kahler} we discuss the K\"ahler property of the model, we prove Theorem \ref{thm:D}, we compare the degeneracy set with the null locus of a semiample line bundle whose first Chern class is hyperbolic (Remark \ref{rem:trusiani} and Example \ref{ex:strict}), and we present several examples, among which those of Theorem \ref{thm:E}.

\medskip

Throughout the paper, complex spaces are reduced and with countable topology, and surfaces are compact and connected.

\subsubsection*{Acknowledgments}
We thank Antonio Trusiani for asking us the question which is addressed in Remark \ref{rem:trusiani}.

\subsubsection*{AI disclosure}
No artificial intelligence was harmed, coerced, harassed, or mistreated during the proving of these theorems, the brainstorming preceding them, as well as the writing of this paper.

Claude (Anthropic) was used to hunt for typos and to polish the English. This explains the otherwise suspicious fluency of a paper written by three Italians.

\section{The degeneracy set and its contraction}\label{sec:degeneracy}

If $X$ is a compact K\"ahler manifold, a class $\alpha \in H^{1,1}(X, \mathbb{R})$ is called \emph{hyperbolic} if it admits a smooth closed representative whose pullback to the universal cover of $X$ has a bounded primitive. This is the terminology of \cite[Definition 2.2]{BKS}, see also \cite[Subsection 2.2]{BCDT}. The notion goes back to Gromov \cite[Subsection 0.2]{Gromov}, who calls $\tilde d$(bounded) the forms with this property; accordingly, such classes are also called $\tilde d$-bounded, for instance in \cite{BCDT}.

We denote by $\mathcal{W}_X \subset H^{1,1}(X,\mathbb{R})$ the convex cone of all nef and big hyperbolic classes. Following \cite[Definition 2.3]{BDET}, the manifold $X$ is said to be \emph{weakly K\"ahler hyperbolic} if $\mathcal{W}_X \neq \emptyset$.

Let now $X$ be a smooth weakly K\"ahler hyperbolic surface and let $Z_X$ be its degeneracy set \cite[Definition 2.24]{BDET}, defined as
$$ Z_X = \bigcap_{[\theta] \in \mathcal{W}_X} \mathrm{Null}([\theta]), $$
where, for a nef class $\alpha$, the \emph{null locus} $\mathrm{Null}(\alpha)$ is the union of the positive-dimensional irreducible analytic subsets $V \subset X$ such that $\alpha^{\dim V} \cdot V = 0$. Recall that, by \cite[Remark 2.25]{BDET}, there exists $[\theta_0] \in \mathcal{W}_X$ such that $Z_X = \mathrm{Null}([\theta_0])$, that $Z_X$ has no isolated points, and that $Z_X = \emptyset$ if and only if $X$ is K\"ahler hyperbolic.

Since $[\theta_0]$ is nef and big and $\dim X = 2$, the set $Z_X$ is the union of the irreducible curves $C \subset X$ such that $[\theta_0] \cdot C = 0$. Recall also that every rational or elliptic curve of $X$ is contained in $Z_X$ \cite[Proposition 4.10]{BDET}.

The set $Z_X$ can be contracted. This is essentially contained in the proof of \cite[Proposition 4.10]{BDET}, where the argument is the following. The non-K\"ahler locus $E_{nK}([\theta_0])$ of Boucksom coincides with $\mathrm{Null}([\theta_0])$ by \cite{CollinsTosatti}; moreover, the irreducible components of the non-K\"ahler locus of a nef and big class on a surface form an exceptional family in the sense of Boucksom \cite[Theorem 3.18]{Boucksom}, and hence have negative definite intersection matrix \cite[Theorem 4.5]{Boucksom}.

This argument applies \textsl{verbatim} to all the components of $Z_X$, although the statement there, as well as the contraction of \cite[Corollary 4.11]{BDET}, only concerns the rational and elliptic ones, which are those relevant for Kobayashi hyperbolicity.

Since we shall use it repeatedly, we record the statement for the whole of $Z_X$, together with an elementary proof.

Here and in the sequel, for a bimeromorphic morphism $\mu \colon Y \to S$ from a smooth surface onto a normal surface, $\mathrm{Exc}(\mu)$ denotes the union of the positive-dimensional fibers of $\mu$. By Zariski's main theorem these fibers are connected and $\mu$ is an isomorphism over the complement of their images, which form a finite set; in particular, $\mathrm{Exc}(\mu)$ is a union of finitely many irreducible curves. As usual, we say that such a $\mu$ is a \emph{smooth modification} of $S$, and that it is a \emph{resolution} of $S$ if, moreover, it is an isomorphism over the regular locus of $S$.

\begin{lem}\label{lem:negdef}
Let $X$ be a smooth weakly K\"ahler hyperbolic surface. Then $Z_X$ has finitely many irreducible components $E_1, \dots, E_n$ (possibly none), and the intersection matrix $(E_i \cdot E_j)$ is negative definite.

In particular, by Grauert's criterion, there exists a bimeromorphic morphism $\pi \colon X \to S$ onto a compact normal surface $S$ such that $\mathrm{Exc}(\pi) = Z_X$, and it is unique up to isomorphism.
\end{lem}

\begin{proof}
Let $[\theta_0] \in \mathcal{W}_X$ be such that $Z_X = \mathrm{Null}([\theta_0])$, and let $E_1, \dots, E_n$ be distinct irreducible curves such that $[\theta_0] \cdot E_i = 0$. Since $[\theta_0]^2 > 0$, by the Hodge index theorem the intersection form is negative definite on $[\theta_0]^\perp \subset H^{1,1}(X, \mathbb{R})$.

Let $G = \sum c_i E_i$ with $c_i \in \mathbb{R}$. Then $[G] \in [\theta_0]^\perp$, so that $G^2 \le 0$, with equality if and only if $[G] = 0$. In the latter case, write $G = P - N$ with $P$, $N$ effective without common components. Then $[P] = [N]$ gives $P^2 = P \cdot N \ge 0$; since $[P] \in [\theta_0]^\perp$, this forces $[P] = 0$, and therefore $P = 0$, since an effective non-zero divisor has positive degree with respect to a K\"ahler form; similarly $N = 0$.

Thus the classes $[E_1], \dots, [E_n]$ are linearly independent and span a negative definite subspace. In particular $n \le h^{1,1}(X) - 1$, so that the curves in $Z_X$ are finite in number.

The existence of $\pi$ follows from Grauert's criterion \cite[Chapter III, Theorem 2.1]{BHPV}, applied to each connected component of $Z_X$.

As for uniqueness, if $\pi' \colon X \to S'$ is another bimeromorphic morphism onto a normal surface with $\mathrm{Exc}(\pi') = Z_X$, then $\pi$ and $\pi'$ contract exactly the same connected curves, so that $\pi' \circ \pi^{-1}$ is a well-defined homeomorphism $S \to S'$; it is holomorphic outside the finite set $\pi(Z_X)$, hence everywhere by the Riemann extension theorem on the normal surface $S$, and the same applies to its inverse.
\end{proof}

Let $\pi \colon X \to S$ be the contraction of $Z_X$. We are interested in the bimeromorphic rigidity of this construction. We begin with a remark which shows that weak K\"ahler hyperbolicity is a property of the whole bimeromorphic class.

\begin{rem}\label{rem:bimeromorphic_projective}
Let $X$ be a smooth weakly K\"ahler hyperbolic surface and let $Y$ be any smooth compact complex surface bimeromorphically equivalent to $X$.
Since the first Betti number $b_1$ is invariant under bimeromorphic transformations of smooth surfaces, and a smooth compact complex surface is K\"ahler if and only if $b_1$ is even \cite{Buchdahl, LamariAIF}, $Y$ is automatically a K\"ahler surface.
Consequently, $Y$ is itself weakly K\"ahler hyperbolic by \cite[Corollary 1.2]{BCDT}. In particular, by \cite[Theorem 4.1]{BDET}, $Y$ is projective and of general type.
Thus, every smooth surface in the bimeromorphic class of a weakly K\"ahler hyperbolic surface is weakly K\"ahler hyperbolic and projective.
\end{rem}

We now prove a strong structural property: the degeneracy set on any smooth bimeromorphic model dominating $S$ is exactly the exceptional locus of the map to $S$.

\begin{prop}\label{prop:main_rigidity}
Let $X$ be a smooth weakly K\"ahler hyperbolic surface, $Z_X$ its degeneracy set, and \mbox{$\pi \colon X \to S$} the contraction of $Z_X$ onto a normal surface $S$. Let $Y$ be a smooth compact complex surface and let $\mu \colon Y \to S$ be a bimeromorphic morphism. Then $Y$ is weakly K\"ahler hyperbolic, and an irreducible curve $C \subset Y$ is contained in $Z_Y$ if and only if it is contracted by $\mu$. In other words, $Z_Y = \mathrm{Exc}(\mu)$.
\end{prop}

\begin{proof}
The surface $Y$ is weakly K\"ahler hyperbolic by Remark \ref{rem:bimeromorphic_projective}. Recall that both $Z_Y$ and $\mathrm{Exc}(\mu)$ are unions of irreducible curves: the former being the null locus of a nef and big class on a surface, the latter as recalled before Lemma \ref{lem:negdef}. It is therefore enough to prove the statement about irreducible curves.

We shall repeatedly use that, if $\nu \colon Y' \to X'$ is a bimeromorphic morphism between smooth weakly K\"ahler hyperbolic surfaces, then $\nu$ induces an isomorphism on fundamental groups and hence, by \cite[Corollary 1.4]{BCDT},
\begin{equation}\label{eq:BCDT}
Z_{Y'} = \nu^{-1}(Z_{X'}) \cup \mathrm{Exc}(\nu).
\end{equation}

\textbf{Step 1: the case where $\mu$ factors through $\pi$.}
Suppose $\mu = \pi \circ \nu$ for some bimeromorphic morphism \mbox{$\nu \colon Y \to X$}. An irreducible curve $C \subset Y$ is contracted by $\mu$ if and only if either $\nu(C)$ is a point, \textsl{i.e.} $C \subset \mathrm{Exc}(\nu)$, or $\nu(C)$ is an irreducible curve contracted by $\pi$, \textsl{i.e.} $\nu(C) \subset Z_X$, which means $C \subset \nu^{-1}(Z_X)$. By \eqref{eq:BCDT}, this happens if and only if $C \subset Z_Y$.

\textbf{Step 2: the general case.}
Resolve the indeterminacies of $\pi^{-1} \circ \mu \colon Y \dashrightarrow X$ via a smooth compact complex surface $W$ and bimeromorphic morphisms $p \colon W \to Y$, $q \colon W \to X$ such that $\mu \circ p = \pi \circ q$. The surface $W$ is weakly K\"ahler hyperbolic by Remark \ref{rem:bimeromorphic_projective}.

By Step 1 applied to $\pi \circ q \colon W \to S$, an irreducible curve of $W$ is contracted by $\pi \circ q = \mu \circ p$ if and only if it is contained in $Z_W$. Moreover, by \eqref{eq:BCDT} applied to $p$, we have $Z_W = p^{-1}(Z_Y) \cup \mathrm{Exc}(p)$.

Let now $C \subset Y$ be an irreducible curve, and let $C' \subset W$ be its strict transform, so that $p(C') = C$ and $C' \not\subset \mathrm{Exc}(p)$. Then $C$ is contracted by $\mu$ if and only if $C'$ is contracted by $\mu \circ p$, if and only if $C' \subset Z_W$, if and only if $C' \subset p^{-1}(Z_Y)$, if and only if $C = p(C') \subset Z_Y$.
\end{proof}

\begin{prop}\label{prop:kobayashi}
Let $X$ be a smooth weakly K\"ahler hyperbolic surface, and let $\pi \colon X \to S$ be the contraction of $Z_X$ given by Lemma \ref{lem:negdef}. Then the normal surface $S$ is Kobayashi hyperbolic.

In particular, the normalization of every irreducible curve in $S$ has genus at least two.
\end{prop}

\begin{proof}
The argument is the same as in \cite[Corollary 4.11]{BDET}: since $S$ is compact, by Brody's theorem \cite[\S 3.6]{Kobayashi} it suffices to show that every entire curve $f \colon \mathbb{C} \to S$ is constant.

If $f$ is not constant, then $f^{-1}(\pi(Z_X))$ is discrete, $\pi(Z_X)$ being finite, and $f$ lifts to a non-constant entire curve $\tilde f \colon \mathbb{C} \to X$: the closure in $\mathbb{C} \times X$ of the graph of $\pi^{-1} \circ f$ over $\mathbb{C} \setminus f^{-1}(\pi(Z_X))$ is an irreducible component of the analytic set $\{(t,x) \mid f(t) = \pi(x)\}$, which is bimeromorphic over $\mathbb{C}$ and contains no fiber $\{t\} \times E_i$, being irreducible and surjective onto $\mathbb{C}$; hence it is finite over $\mathbb{C}$ and its normalization is isomorphic to $\mathbb{C}$.

By \cite[Proposition 4.10]{BDET} the image of $\tilde f$ is contained in $Z_X$, so that $f = \pi \circ \tilde f$ is constant, a contradiction.

The last assertion follows, since an irreducible curve whose normalization has genus at most one is the image of a non-constant entire curve.
\end{proof}

\section{The K\"ahler hyperbolic model}\label{sec:model}

Motivated by the structural rigidity proved in Proposition \ref{prop:main_rigidity}, we now single out a distinguished normal surface in the bimeromorphic class of a weakly K\"ahler hyperbolic surface.

\begin{defn}\label{def:KH_model}
A compact complex normal surface $S$ is called a \emph{K\"ahler hyperbolic model} if there exist a smooth weakly K\"ahler hyperbolic surface $X$ and a bimeromorphic morphism $\mu \colon X \to S$ such that $\mathrm{Exc}(\mu) = Z_X$.
\end{defn}

In other words, by Lemma \ref{lem:negdef}, $S$ is a K\"ahler hyperbolic model if and only if it is the contraction of the degeneracy set of some smooth weakly K\"ahler hyperbolic surface.

Moreover, by Proposition \ref{prop:main_rigidity}, the condition of Definition \ref{def:KH_model} does not depend on the smooth surface chosen: a compact normal surface $S$ is a K\"ahler hyperbolic model if and only if, for one (equivalently, for every) smooth modification $\mu \colon Y \to S$, the surface $Y$ is weakly K\"ahler hyperbolic and $\mathrm{Exc}(\mu) = Z_Y$.

\begin{prop}\label{prop:gromov_compat}
A smooth compact complex surface $S$ is a K\"ahler hyperbolic model in the sense of Definition \ref{def:KH_model} if and only if it is K\"ahler hyperbolic in the original sense of Gromov \cite{Gromov}.
\end{prop}

\begin{proof}
Let $S$ be a smooth K\"ahler hyperbolic surface in the sense of Gromov. By definition, it is also weakly K\"ahler hyperbolic and, by \cite[Remark 2.25]{BDET}, its degeneracy set is empty. Setting $X = S$ and $\mu = \mathrm{Id}_S$, we have $\mathrm{Exc}(\mathrm{Id}_S) = \emptyset = Z_S$. Thus, $S$ satisfies Definition \ref{def:KH_model}.

Conversely, suppose $S$ is a smooth surface satisfying Definition \ref{def:KH_model}, and let $\mu \colon X \to S$ be as in the definition. By uniqueness of the contraction, $\mu$ is the contraction of $Z_X$, and we can apply Proposition \ref{prop:main_rigidity} with $Y = S$ and the bimeromorphic morphism $\mathrm{Id}_S \colon S \to S$: the surface $S$ is weakly K\"ahler hyperbolic and $Z_S = \mathrm{Exc}(\mathrm{Id}_S) = \emptyset$.

By \cite[Remark 2.25]{BDET}, a weakly K\"ahler hyperbolic manifold with empty degeneracy set is K\"ahler hyperbolic in the sense of Gromov.
\end{proof}

\begin{thm}\label{thm:existence_uniqueness}
In every bimeromorphic class of compact complex surfaces containing a smooth weakly K\"ahler hyperbolic surface, there exists a unique (up to isomorphism) K\"ahler hyperbolic model. It is the contraction of the degeneracy set of any smooth surface of the class, for instance of its minimal model.
\end{thm}

\begin{proof}
\textbf{Existence.} Let the bimeromorphic class contain a smooth weakly K\"ahler hyperbolic surface $X$. By Lemma \ref{lem:negdef}, we can contract $Z_X$ to obtain a compact normal surface $S$ and a morphism \mbox{$\pi \colon X \to S$} with $\mathrm{Exc}(\pi) = Z_X$. Thus, $S$ is a K\"ahler hyperbolic model by Definition \ref{def:KH_model}. By Remark \ref{rem:bimeromorphic_projective}, every smooth surface of the class is weakly K\"ahler hyperbolic, so that we may take for $X$ any of them, for instance the (unique) minimal model of the class; by the uniqueness proved below, all the surfaces obtained in this way are isomorphic.

\textbf{Uniqueness.} Let $S_1$ and $S_2$ be two K\"ahler hyperbolic models in the same bimeromorphic class. By definition, there exist smooth weakly K\"ahler hyperbolic surfaces $X_1$ and $X_2$ in the class, along with morphisms $\pi_1 \colon X_1 \to S_1$ and $\pi_2 \colon X_2 \to S_2$ such that $\mathrm{Exc}(\pi_1) = Z_{X_1}$ and $\mathrm{Exc}(\pi_2) = Z_{X_2}$.

Since $X_1$ and $X_2$ are bimeromorphically equivalent, we can consider a smooth compact complex surface $W$ equipped with bimeromorphic morphisms $p_1 \colon W \to X_1$ and $p_2 \colon W \to X_2$ resolving the indeterminacies of the bimeromorphic map between them.

Consider the composed bimeromorphic morphisms $\mu_1 = \pi_1 \circ p_1 \colon W \to S_1$ and $\mu_2 = \pi_2 \circ p_2 \colon W \to S_2$. Applying Proposition \ref{prop:main_rigidity} to the surface $W$ and to the morphisms $\mu_1$ and $\mu_2$, we deduce that:
$$ \mathrm{Exc}(\mu_1) = Z_W \quad \text{and} \quad \mathrm{Exc}(\mu_2) = Z_W. $$
This means that both normal surfaces $S_1$ and $S_2$ are obtained from $W$ by contracting exactly the same configuration of curves $Z_W$. Since the contraction of a given exceptional locus in a complex surface yields a uniquely defined normal space (up to isomorphism), we conclude that $S_1 \simeq S_2$.
\end{proof}

For a smooth weakly K\"ahler hyperbolic surface $X$ we denote by $\pi_X \colon X \to S_X$ the contraction of $Z_X$; recall that $\pi_X$ is proper with connected fibers and that $S_X$ is normal.

By Theorem \ref{thm:existence_uniqueness}, $S_X$ is the K\"ahler hyperbolic model of the bimeromorphic class of $X$, and up to isomorphism it depends only on this class; we also call it the \emph{K\"ahler hyperbolic model of $X$}.

As a consequence, $S_X$ is smooth if and only if the bimeromorphic class of $X$ contains a K\"ahler hyperbolic surface. Indeed, if $S_X$ is smooth then it is K\"ahler hyperbolic, by Proposition \ref{prop:gromov_compat}; conversely, a K\"ahler hyperbolic surface $Y$ in the class is a K\"ahler hyperbolic model, again by Proposition \ref{prop:gromov_compat}, so that $Y \simeq S_X$ by Theorem \ref{thm:existence_uniqueness}.

In this case, such a surface is unique up to isomorphism, and it is the minimal model of the class, since a K\"ahler hyperbolic surface contains no rational curves \cite[Subsection 2.3]{BDET}.

\begin{rem}[On the normality assumption]\label{rem:normality}
The normality of $S$ in Definition \ref{def:KH_model} should not be dropped by declaring a non-normal surface to be a K\"ahler hyperbolic model when its normalization is.

First of all, uniqueness would be lost. If $p \ne q$ are two points of a K\"ahler hyperbolic model $S$, identifying $p$ with $q$ produces a compact non-normal surface $S_{p,q}$ whose normalization is $S$. An isomorphism $S_{p,q} \simeq S_{p',q'}$ lifts to the normalizations, \textsl{i.e.} to an automorphism of $S$, which maps the preimage $\{p, q\}$ of the non-normal point to $\{p', q'\}$.

On the other hand, $\mathrm{Aut}(S)$ is finite: an automorphism of $S$ lifts to the minimal resolution of $S$, hence it induces a bimeromorphic self-map of the minimal model of the bimeromorphic class of $S$, which is of general type by Remark \ref{rem:bimeromorphic_projective}, and the group of bimeromorphic self-maps of a surface of general type is finite.

Since the pairs of points of $S$ form a four-dimensional family, one obtains in this way uncountably many pairwise non-isomorphic non-normal surfaces with normalization $S$, and Theorem \ref{thm:existence_uniqueness} would fail.

Secondly, the whole analysis of Subsection \ref{sec:functoriality} and of Sections \ref{sec:mumford} and \ref{sec:kahler} relies on the normality of $S$, and in particular on the fact that its singularities are isolated: this is used in the extension arguments of the next subsection, in Mumford's numerical pullback and in Fujiki's criterion.
\end{rem}

\subsection{Functoriality and a universal property}\label{sec:functoriality}

In this subsection we show that the contraction of the degeneracy set is functorial, and we characterize the K\"ahler hyperbolic model by a universal property.

We shall repeatedly use that, for a nef and big class $\beta$ on a compact K\"ahler surface, $\mathrm{Null}(\beta)$ is the union of the irreducible curves $C$ with $\beta \cdot C = 0$, and that these curves are finite in number, as in the proof of Lemma \ref{lem:negdef}.

Everything rests on the following simple observation, whose only idea is to add a nef class to a class of $\mathcal{W}_X$.

\begin{lem}\label{lem:nef_hyperbolic}
Let $X$ be a smooth weakly K\"ahler hyperbolic surface and let $\alpha \in H^{1,1}(X, \mathbb{R})$ be a nef hyperbolic class, not necessarily big. Then $\alpha \cdot E = 0$ for every irreducible curve $E \subset Z_X$.
\end{lem}

\begin{proof}
Let $[\theta_0] \in \mathcal{W}_X$ and consider $[\theta_0] + \alpha$. It is nef, being a sum of nef classes.

It is big, since the sum of a big class and a nef class is big: if $T \ge \varepsilon \kappa$ is a K\"ahler current in $[\theta_0]$, for some K\"ahler form $\kappa$ and some $\varepsilon > 0$, and $\alpha_\delta \ge -\delta \kappa$ is a smooth form in $\alpha$, then $T + \alpha_\delta \ge (\varepsilon - \delta) \kappa$ is a K\"ahler current in $[\theta_0] + \alpha$ for $\delta < \varepsilon$.

It is hyperbolic, since the sum of two smooth representatives with bounded primitives on the universal cover has a bounded primitive.

Hence $[\theta_0] + \alpha \in \mathcal{W}_X$, and by definition of $Z_X$
$$ Z_X \subset \mathrm{Null}([\theta_0] + \alpha). $$
The right-hand side is the union of the finitely many irreducible curves on which $[\theta_0] + \alpha$ has degree zero, so that an irreducible curve $E \subset Z_X$ is one of them, \textsl{i.e.} $([\theta_0] + \alpha) \cdot E = 0$. Since both $[\theta_0] \cdot E$ and $\alpha \cdot E$ are non-negative, the two classes being nef, we conclude that $\alpha \cdot E = 0$.
\end{proof}

Note that bigness enters only through $[\theta_0]$, to guarantee that $\mathrm{Null}([\theta_0] + \alpha)$ is a union of curves: the class $\alpha$ may well fail to be big, and this is exactly what is needed below.

\begin{prop}\label{prop:contracted}
Let $X$ be a smooth weakly K\"ahler hyperbolic surface and let $S$ be a compact normal complex surface. Assume that there exist a smooth modification $\pi \colon X' \to S$ with $X'$ K\"ahler and a nef hyperbolic class $\theta' \in H^{1,1}(X', \mathbb{R})$ such that $\theta' \cdot C' > 0$ for every irreducible curve $C' \subset X'$ which is not contracted by $\pi$.

Then every holomorphic map $f \colon X \to S$ maps each irreducible curve of $Z_X$ to a point.

In particular, this holds if $S$ is a K\"ahler hyperbolic model.
\end{prop}

\begin{proof}
We first check the special case. If $S$ is a K\"ahler hyperbolic model, let $\pi \colon X' \to S$ be the contraction of $Z_{X'}$ for a smooth weakly K\"ahler hyperbolic surface $X'$, and let $[\theta'] \in \mathcal{W}_{X'}$ be such that $\mathrm{Null}([\theta']) = Z_{X'} = \mathrm{Exc}(\pi)$, which exists by \cite[Remark 2.25]{BDET}; then $\theta' \cdot C' > 0$ for every curve $C'$ not contracted by $\pi$, and the hypotheses of the general statement are satisfied.

We now prove the general statement. We may assume that $f$ is not constant. Let $B := \pi(\mathrm{Exc}(\pi))$, which is a finite subset of $S$; since $f(X)$ is connected and not a point, it is not contained in $B$.

On the other hand, $\pi$ is an isomorphism over $S \setminus B$, so that the indeterminacy locus of the meromorphic map $\pi^{-1} \colon S \dashrightarrow X'$ is contained in $B$, and the composition $\pi^{-1} \circ f \colon X \dashrightarrow X'$ is a meromorphic map: the composition of a holomorphic map with a meromorphic one is meromorphic as soon as the image of the former is not contained in the indeterminacy locus of the latter.

Set $X^\circ := X \setminus f^{-1}(B)$, on which $\pi^{-1} \circ f$ is holomorphic, and let $\Gamma \subset X \times X'$ be the graph of $\pi^{-1} \circ f$, \textsl{i.e.} the closure of the graph of its restriction to $X^\circ$.

Let $\hat X \to \Gamma$ be a resolution of singularities of $\Gamma$, and let $\beta \colon \hat X \to X$ and $g \colon \hat X \to X'$ be the compositions with the two projections. Then $\hat X$ is a smooth compact complex surface, $\beta$ is a bimeromorphic morphism, $g$ is holomorphic, and $\pi \circ g = f \circ \beta$ on the whole of $\hat X$, since the two sides agree on the dense open subset $\beta^{-1}(X^\circ)$.

In particular $\hat X$ is K\"ahler and weakly K\"ahler hyperbolic by Remark \ref{rem:bimeromorphic_projective}, being bimeromorphic to $X$, and, since $\beta$ is a bimeromorphic morphism between smooth compact complex surfaces, hence induces an isomorphism on fundamental groups, \cite[Corollary 1.4]{BCDT} gives
$$ Z_{\hat X} = \beta^{-1}(Z_X) \cup \mathrm{Exc}(\beta). $$

Let now $E \subset Z_X$ be an irreducible curve and let $E' \subset \hat X$ be its strict transform, so that $\beta(E') = E$ and $E' \subset \beta^{-1}(Z_X) \subset Z_{\hat X}$.

Consider the class $\alpha := g^* \theta'$ on $\hat X$. It is nef, as the pullback of a nef class under a holomorphic map. It is hyperbolic: if $\theta'$ is a smooth representative with $p'^* \theta' = d\eta'$ for a bounded $1$-form $\eta'$ on the universal cover $p' \colon \tilde X' \to X'$, and $\tilde g$ is a lifting of $g$ to the universal covers $\hat p \colon \tilde{\hat X} \to \hat X$ and $p'$, then
$$ \hat p^* g^* \theta' = \tilde g^* p'^* \theta' = d(\tilde g^* \eta'), $$
and $\tilde g^* \eta'$ is bounded by \cite[Lemma 2.28]{BDET}.

By Lemma \ref{lem:nef_hyperbolic} applied to $\hat X$ and $\alpha$, and by the projection formula,
$$ 0 = \alpha \cdot E' = \theta' \cdot g_* E'. $$
If $g(E')$ is a point, then $f(E) = f(\beta(E')) = \pi(g(E'))$ is a point. Otherwise $g_* E'$ is a positive multiple of the irreducible curve $C' := g(E')$, so that $\theta' \cdot C' = 0$, and by hypothesis $C'$ is contracted by $\pi$: again $f(E) = \pi(C')$ is a point.
\end{proof}

\begin{rem}\label{rem:where_big}
When $S$ is a K\"ahler hyperbolic surface and $f$ is dominant, Lemma \ref{lem:nef_hyperbolic} is not needed: if $\omega_S$ is a K\"ahler form with a bounded primitive on the universal cover, the class of $f^* \omega_S$ is nef and hyperbolic, and it is big, since
$$ (f^* \omega_S)^2 = \deg f \cdot \int_S \omega_S^2 > 0; $$
hence it belongs to $\mathcal{W}_X$, and $Z_X \subset \mathrm{Null}([f^* \omega_S])$, which is the union of the curves contracted by $f$.

But if $f(X)$ is a curve, then $[f^* \omega_S]$ is not big, and Lemma \ref{lem:nef_hyperbolic} is really needed, even in the smooth case.
\end{rem}

\begin{cor}[Functoriality]\label{cor:functoriality}
Let $X$ be a smooth weakly K\"ahler hyperbolic surface.
\begin{enumerate}
\item Every holomorphic map $f \colon X \to S$ to a surface $S$ as in Proposition \ref{prop:contracted}, in particular to a K\"ahler hyperbolic model, factors uniquely as $f = \bar f \circ \pi_X$ with $\bar f \colon S_X \to S$ holomorphic.
\item The same holds for every holomorphic map $f \colon X \to N$ to a compact K\"ahler hyperbolic manifold $N$ of arbitrary dimension.
\end{enumerate}
\end{cor}

\begin{proof}
(1) By Proposition \ref{prop:contracted}, $f$ maps every irreducible curve of $Z_X$ to a point, hence it is constant on every connected component of $Z_X$. The fibers of $\pi_X$ are points or connected components of $Z_X$, so that $f$ is constant on the fibers of $\pi_X$.

Since $\pi_X$ is proper and surjective, it is a quotient map, and there is a unique continuous map $\bar f \colon S_X \to S$ with $f = \bar f \circ \pi_X$.

This map is holomorphic on $S_X \setminus \pi_X(Z_X)$, where it coincides with $f \circ \pi_X^{-1}$, and it is continuous everywhere; since $S_X$ is normal and $\pi_X(Z_X)$ is finite, by the Riemann extension theorem $\bar f$ is holomorphic also at the points of $\pi_X(Z_X)$.

(2) Let $\omega_N$ be a K\"ahler form on $N$ whose pullback to the universal cover has a bounded primitive. The class of $f^* \omega_N$ is nef, and it is hyperbolic by \cite[Lemma 2.28]{BDET}; hence, by Lemma \ref{lem:nef_hyperbolic},
$$ \int_E f^* \omega_N = 0 $$
for every irreducible curve $E \subset Z_X$. Since $\omega_N$ is a K\"ahler form, $f$ maps $E$ to a point, and one concludes as in (1).
\end{proof}

In other words, $S_X$ is universal among holomorphic maps from $X$ to K\"ahler hyperbolic models and to compact K\"ahler hyperbolic manifolds: every such map factors through $S_X$.

\begin{rem}\label{rem:functoriality}
\begin{enumerate}
\item If $f$ is a bimeromorphic morphism onto a K\"ahler hyperbolic model $S$, Proposition \ref{prop:contracted} gives $Z_X \subset \mathrm{Exc}(f)$; the reverse inclusion, and hence $S \simeq S_X$, is the content of Proposition \ref{prop:main_rigidity}. Thus Proposition \ref{prop:contracted} extends one half of the rigidity statement to arbitrary holomorphic maps.
\item In general $\bar f$ is not finite, since $f$ may contract curves not contained in $Z_X$: for instance, if $X = C_1 \times C_2$ and $S = C_1 \times C_3$ are products of curves of genus at least two, then $Z_X = \emptyset$, $S_X = X$, $\bar f = f$, and $f(x, y) = (x, c)$ contracts the fibers $\{x\} \times C_2$.
\item If $f$ contracts exactly the curves of $Z_X$, then $\bar f$ has finite fibers: $f$ is not constant, since otherwise it would contract every curve of $X$, and, for $s \in S$, the one-dimensional irreducible components of $f^{-1}(s)$ are curves contracted by $f$, hence contained in $Z_X$, so that $\bar f^{-1}(s) = \pi_X(f^{-1}(s))$ is a finite set. In this case, if $S$ is a K\"ahler space, then so is $S_X$, by a theorem of V\^aj\^aitu \cite[Theorem 1]{Vajaitu}, see Remark \ref{rem:finite_fibers} below.
\end{enumerate}
\end{rem}

We now compare the K\"ahler hyperbolic model with the other normal surfaces of its bimeromorphic class. Corollary \ref{cor:functoriality} singles out the following property.

\begin{defn}\label{def:degeneracy_contracting}
Let $S$ be a compact normal surface bimeromorphic to a smooth weakly K\"ahler hyperbolic surface. We say that $S$ \emph{contracts degeneracy sets} if every holomorphic map $f \colon Y \to S$ from a smooth weakly K\"ahler hyperbolic surface $Y$ maps each irreducible curve of $Z_Y$ to a point.
\end{defn}

By Proposition \ref{prop:contracted}, K\"ahler hyperbolic models contract degeneracy sets. The converse does not hold, see Example \ref{ex:diagonal} below; the precise relation between the two notions is the following.

\begin{prop}\label{prop:degeneracy_contracting}
Let $S$ be a compact normal surface bimeromorphic to a smooth weakly K\"ahler hyperbolic surface, and let $\pi \colon X \to S$ be its minimal resolution, so that $X$ is weakly K\"ahler hyperbolic by Remark \ref{rem:bimeromorphic_projective}. The following are equivalent:
\begin{enumerate}
\item $S$ contracts degeneracy sets;
\item $Z_X \subset \mathrm{Exc}(\pi)$;
\item the bimeromorphic map $\pi \circ \pi_X^{-1} \colon S_X \dashrightarrow S$ is a morphism;
\item there exists a bimeromorphic morphism $S_X \to S$.
\end{enumerate}
Moreover, condition (2) holds for the minimal resolution if and only if it holds for every smooth modification of $S$.
\end{prop}

\begin{proof}
(1) $\Rightarrow$ (2) follows by applying (1) to $\pi$ itself.

(2) $\Rightarrow$ (1): let $[\theta_0] \in \mathcal{W}_X$ be such that $\mathrm{Null}([\theta_0]) = Z_X$. An irreducible curve not contracted by $\pi$ is not contained in $Z_X$, hence it has positive degree with respect to $[\theta_0]$, so that $S$ satisfies the hypotheses of Proposition \ref{prop:contracted} with $X' = X$ and $\theta' = \theta_0$.

(2) $\Rightarrow$ (3): by (2), the map $\pi$ is constant on every connected component of $Z_X$, hence on the fibers of $\pi_X$, and as in the proof of Corollary \ref{cor:functoriality} it factors as $\pi = \varphi \circ \pi_X$ with $\varphi \colon S_X \to S$ holomorphic. Since $\varphi$ and $\pi \circ \pi_X^{-1}$ agree on a dense open subset of $S_X$, they coincide.

(3) $\Rightarrow$ (4) is clear.

We now prove the last assertion. Every smooth modification of $S$ factors through the minimal resolution, so it is of the form $\pi \circ \nu$ for a bimeromorphic morphism $\nu \colon X_1 \to X$ from a smooth surface. By \eqref{eq:BCDT} we have
$$ Z_{X_1} = \nu^{-1}(Z_X) \cup \mathrm{Exc}(\nu), \qquad \mathrm{Exc}(\pi \circ \nu) = \nu^{-1}(\mathrm{Exc}(\pi)) \cup \mathrm{Exc}(\nu). $$
Taking strict transforms, one sees that $Z_{X_1} \subset \mathrm{Exc}(\pi \circ \nu)$ if and only if $Z_X \subset \mathrm{Exc}(\pi)$.

(4) $\Rightarrow$ (2): let $\varphi \colon S_X \to S$ be a bimeromorphic morphism and let $\pi_0 \colon X_0 \to S_X$ be the minimal resolution of $S_X$. Then $\varphi \circ \pi_0 \colon X_0 \to S$ is a smooth modification of $S$, and
$$ \mathrm{Exc}(\varphi \circ \pi_0) \supset \mathrm{Exc}(\pi_0) = Z_{X_0} $$
by Proposition \ref{prop:main_rigidity}, since $S_X$ is a K\"ahler hyperbolic model. By the last assertion, condition (2) holds for the minimal resolution $\pi$ as well.
\end{proof}

By Proposition \ref{prop:degeneracy_contracting}, the surfaces contracting degeneracy sets in a given bimeromorphic class are exactly the normal surfaces dominated by $S_X$, \textsl{i.e.} the further contractions of $S_X$, and the K\"ahler hyperbolic model corresponds to the extreme case $\mathrm{Exc}(\pi) = Z_X$. In particular, a smooth surface which contracts degeneracy sets is the K\"ahler hyperbolic model of its class, since then $\mathrm{Exc}(\pi) = \emptyset$.

In general, the K\"ahler hyperbolic model of the class is characterized among the surfaces contracting degeneracy sets by a universal property.

\begin{prop}\label{prop:universal}
Fix a bimeromorphic class of compact complex surfaces containing a smooth weakly K\"ahler hyperbolic surface $X$.
\begin{enumerate}
\item For every normal surface $S$ in the class which contracts degeneracy sets, every bimeromorphic map $S_X \dashrightarrow S$ is a morphism.
\item A normal surface $S$ in the class which contracts degeneracy sets is the K\"ahler hyperbolic model of the class if and only if every bimeromorphic morphism $S' \to S$ from a normal surface $S'$ which contracts degeneracy sets is an isomorphism.
\item A normal surface $S$ in the class is the K\"ahler hyperbolic model of the class if and only if it contracts degeneracy sets and admits a bimeromorphic morphism $\mu \colon Y \to S$ from a smooth weakly K\"ahler hyperbolic surface $Y$ with $\mathrm{Exc}(\mu) \subset Z_Y$.
\end{enumerate}
\end{prop}

\begin{proof}
(1) Let $S_X \dashrightarrow S$ be a bimeromorphic map, and let $W$ be a smooth surface, with bimeromorphic morphisms $p \colon W \to X$ and $\mu \colon W \to S$, which resolves the indeterminacies of the induced bimeromorphic map $X \dashrightarrow S$.

By Proposition \ref{prop:main_rigidity} applied to $\pi_X \circ p$, we have $Z_W = \mathrm{Exc}(\pi_X \circ p)$, so that $\pi_X \circ p$ is the contraction of $Z_W$. Since $S$ contracts degeneracy sets, $\mu$ maps every curve of $Z_W$ to a point, hence it is constant on the fibers of $\pi_X \circ p$, and as in the proof of Corollary \ref{cor:functoriality} it factors as $\mu = \varphi \circ \pi_X \circ p$ with $\varphi \colon S_X \to S$ holomorphic.

Then $\varphi$ agrees with the given bimeromorphic map $S_X \dashrightarrow S$ on a dense open subset, hence everywhere.

(2) Suppose that $S$ is the K\"ahler hyperbolic model, and let $\psi \colon S' \to S$ be a bimeromorphic morphism from a normal surface $S'$ which contracts degeneracy sets. Let $\mu' \colon Y \to S'$ be a resolution with $Y$ smooth, hence weakly K\"ahler hyperbolic.

Then $\psi \circ \mu' \colon Y \to S$ is a bimeromorphic morphism onto a K\"ahler hyperbolic model, so that $\mathrm{Exc}(\psi \circ \mu') = Z_Y$ by Proposition \ref{prop:main_rigidity}: in other words, $\psi \circ \mu'$ is the contraction of $Z_Y$, and we may identify $S$ with $S_Y$ and $\psi \circ \mu'$ with $\pi_Y$.

Since $S'$ contracts degeneracy sets, the map $\mu'$ is constant on the fibers of $\pi_Y$, hence it factors as $\mu' = \rho \circ \pi_Y$ with $\rho \colon S_Y \to S'$ holomorphic, again as in the proof of Corollary \ref{cor:functoriality}.

Now $\psi \circ \rho \circ \pi_Y = \psi \circ \mu' = \pi_Y$ and $\pi_Y$ is surjective, so that $\psi \circ \rho = \mathrm{Id}_{S_Y}$. Hence $\rho$ is injective; it is also surjective, since so is $\mu' = \rho \circ \pi_Y$, and therefore it is bijective. From $\psi \circ \rho = \mathrm{Id}_{S_Y}$ we then get $\rho \circ \psi = \mathrm{Id}_{S'}$, so that $\psi$ is an isomorphism, with inverse $\rho$.

Conversely, let $S$ be a surface contracting degeneracy sets such that every bimeromorphic morphism onto $S$ from a normal surface contracting degeneracy sets is an isomorphism. By (1), any bimeromorphic map $S_X \dashrightarrow S$ is a morphism, and $S_X$ contracts degeneracy sets by Proposition \ref{prop:contracted}, being a K\"ahler hyperbolic model. Hence $S_X \to S$ is an isomorphism, and $S$ is the K\"ahler hyperbolic model.

(3) If $S$ is the K\"ahler hyperbolic model, it contracts degeneracy sets by Proposition \ref{prop:contracted}, and $\mu = \pi_Y \colon Y \to S_Y = S$ has the required property for any smooth $Y$ with $S_Y \simeq S$. Conversely, if $S$ contracts degeneracy sets and $\mu \colon Y \to S$ is as in (3), then $Z_Y \subset \mathrm{Exc}(\mu)$, so that $\mathrm{Exc}(\mu) = Z_Y$ and $S$ is a K\"ahler hyperbolic model by Definition \ref{def:KH_model}.
\end{proof}

\begin{ex}[Contracting degeneracy sets does not characterize the model]\label{ex:diagonal}
Let $C$ be a smooth curve of genus $g \ge 2$, let $X = C \times C$, which is K\"ahler hyperbolic, so that $Z_X = \emptyset$ and $S_X = X$, and let $\Delta \subset X$ be the diagonal. Since $N_\Delta \simeq T_C$, we have $\Delta^2 = 2 - 2g < 0$, and by Grauert's criterion we can contract $\Delta$ to a point, obtaining a compact normal surface $S$ with one singular point and a bimeromorphic morphism $\pi \colon X \to S$ with $\mathrm{Exc}(\pi) = \Delta$.

The surface $S$ is indeed singular: if it were smooth, $\pi$ would be a composition of blow-ups of points, and $\Delta$ would be a rational $(-1)$-curve.

The surface $S$ contracts degeneracy sets: $\pi$ is a resolution, and $X$ carries K\"ahler classes which are hyperbolic, for instance the class of the product of the Poincar\'e metrics of the two factors, whose pullback to the bidisc has a bounded primitive. Such a class is nef, hyperbolic and positive on every curve, so that Proposition \ref{prop:contracted} applies.

But $S$ is not a K\"ahler hyperbolic model: by Theorem \ref{thm:existence_uniqueness}, the K\"ahler hyperbolic model of the bimeromorphic class of $X$ is the contraction of $Z_X = \emptyset$, \textsl{i.e.} $X$ itself, and $S \not\simeq X$. Equivalently, $\mathrm{Exc}(\pi) = \Delta \not\subset Z_X = \emptyset$. In terms of Proposition \ref{prop:universal} (2), the bimeromorphic morphism $\pi \colon S_X = X \to S$ is not an isomorphism.
\end{ex}

\begin{rem}[Which curves lie in $Z_X$]\label{rem:detecting}
Let $X$ be a smooth weakly K\"ahler hyperbolic surface. It is in general not easy to decide which curves of $X$ are contained in $Z_X$. Besides the fact that $Z_X$ contains every rational or elliptic curve of $X$ \cite[Proposition 4.10]{BDET}, we have the following two criteria for an irreducible curve $E \subset X$.

On the one hand, if the image of $\pi_1(E) \to \pi_1(X)$ is finite, then $E \subset Z_X$ by \cite[Proposition 2.26]{BDET}. This criterion applies to curves of arbitrary genus: see Proposition \ref{prop:genus_g} below, where $Z_X$ is a smooth hyperelliptic curve of any prescribed genus $g \ge 2$.

On the other hand, if $X$ admits a holomorphic map $\phi \colon X \to N$ to a compact K\"ahler hyperbolic manifold which is not constant on $E$, then $E \not\subset Z_X$, by Corollary \ref{cor:functoriality} (2).
\end{rem}

\section{Positivity of the canonical divisor and Mumford intersection}\label{sec:mumford}

A fundamental feature of K\"ahler hyperbolic manifolds is the strict positivity (ampleness) of their canonical bundle, see \cite{CY} and \cite[Subsection 2.3]{BDET}. When passing to the K\"ahler hyperbolic model $S$, one faces a technical obstruction: the singularities of $S$ produced by the contraction of $Z_X$ are, in general, not rational, since $Z_X$ may contain curves of arithmetic genus $g \ge 1$. Consequently $S$ is in general not $\mathbb{Q}$-factorial, and there is no \textsl{a priori} reason for the canonical divisor $K_S$ to be $\mathbb{Q}$-Cartier.

Here, as usual, for $m \in \mathbb{Z}$ we denote by
$$ \mathcal{O}_S(mK_S) := \iota_* \mathcal{O}_{S_{\mathrm{reg}}}(mK_{S_{\mathrm{reg}}}) $$
the reflexive sheaf on $S$ whose sections are the $m$-canonical forms on $S_{\mathrm{reg}}$, where $\iota \colon S_{\mathrm{reg}} \hookrightarrow S$ is the inclusion; $K_S$ is said to be $\mathbb{Q}$-Cartier if $\mathcal{O}_S(mK_S)$ is invertible for some $m > 0$, and $S$ is said to be $\mathbb{Q}$-Gorenstein if $K_S$ is $\mathbb{Q}$-Cartier. (Note however that non-rational singularities may well be Gorenstein: this is the case for instance for simple-elliptic singularities and cusps, as well as for all normal hypersurface singularities, which are always Gorenstein and do occur on K\"ahler hyperbolic models, see Example \ref{ex:double_covers}.)

Thus, one cannot in general define the intersection of $K_S$ with curves passing through the singular points in the standard sense.

To overcome this, we rely on Mumford's numerical intersection theory for normal surfaces \cite{Mumford}. Let \mbox{$\pi \colon X \to S$} be the contraction of $Z_X = \bigcup_{i=1}^n E_i$. Since the intersection matrix $(E_i \cdot E_j)$ is negative definite, it is invertible over $\mathbb{Q}$. Therefore, there exists a unique $\mathbb{Q}$-divisor $E^* = \sum_{i=1}^n a_i E_i$ supported on $Z_X$ such that
$$ (K_X - E^*) \cdot E_j = 0 \quad \text{for all } j = 1, \dots, n. $$
We define the numerical pullback of the canonical divisor as
$$
\pi^* K_S := K_X - E^*,
$$
regarded as a $\mathbb{Q}$-divisor class on $X$ (this is Mumford's pullback of the Weil divisor $K_S = \pi_* K_X$, since the strict transform of $\pi_* K_X$ differs from $K_X$ by a divisor supported on $Z_X$), and, for an irreducible curve $\Gamma \subset S$ with strict transform $\Gamma' \subset X$, we set $K_S \cdot \Gamma := (\pi^* K_S) \cdot \Gamma'$ and $K_S^2 := (\pi^* K_S)^2$.

By analogy with the Nakai--Moishezon criterion, $K_S$ is said to be \emph{Mumford-ample} if $K_S^2 > 0$ and $K_S \cdot \Gamma > 0$ for every irreducible curve $\Gamma \subset S$. If $K_S$ happens to be $\mathbb{Q}$-Cartier, these definitions agree with the usual ones, see the proof of Corollary \ref{cor:QGorenstein} below.

\begin{thm}\label{thm:mumford_ample}
Let $S$ be a K\"ahler hyperbolic model and let $\pi \colon X \to S$ be its minimal resolution. Then $X$ is the minimal model of its bimeromorphic class, $\mathrm{Exc}(\pi) = Z_X$, and the canonical divisor $K_S$ of $S$ is Mumford-ample. More precisely:
\begin{enumerate}
 \item $(\pi^* K_S) \cdot C > 0$ for every irreducible curve $C \subset X$ not contained in $Z_X$, while $(\pi^* K_S) \cdot C = 0$ for every irreducible curve $C \subset Z_X$.
 \item $(\pi^* K_S)^2 > 0$.
\end{enumerate}
In particular, $\pi^* K_S$ is a nef and big $\mathbb{Q}$-divisor class whose null locus is exactly $Z_X$.
\end{thm}

\begin{proof}
Let $X_0$ be the minimal model of the bimeromorphic class of $S$. By Remark \ref{rem:bimeromorphic_projective}, $X_0$ is a smooth weakly K\"ahler hyperbolic surface, and by Theorem \ref{thm:existence_uniqueness} the contraction of $Z_{X_0}$ is isomorphic to $S$. We thus obtain a smooth modification $\pi_0 \colon X_0 \to S$ with $\mathrm{Exc}(\pi_0) = Z_{X_0}$.

Since $X_0$ contains no $(-1)$-curves at all, no connected component of $Z_{X_0}$ is contracted to a smooth point of $S$, and $\pi_0$ is a minimal resolution of $S$; by uniqueness of the minimal resolution we may assume $X = X_0$ and $\pi = \pi_0$. Write $Z_X = \bigcup_{i=1}^n E_i$.

Because $X$ is a minimal surface of general type, its canonical divisor $K_X$ is nef and big. In particular, for every irreducible component $E_j \subset Z_X$, we have $K_X \cdot E_j \ge 0$.

By the definition of the Mumford numerical pullback, $E^* = \sum_{i=1}^n a_i E_i$ is the unique $\mathbb{Q}$-divisor supported on $Z_X$ satisfying $E^* \cdot E_j = K_X \cdot E_j$ for all $j$. Thus, $E^* \cdot E_j \ge 0$ for all $j=1, \dots, n$.

We now show directly that this implies $a_i \le 0$ for all $i$. Suppose by contradiction that some coefficient $a_i$ is strictly positive. We can decompose $E^*$ into its positive and negative parts by writing $E^* = E^+ - E^-$, where $E^+ = \sum_{a_i > 0} a_i E_i$ and $E^- = \sum_{a_i \le 0} -a_i E_i$.
Both $E^+$ and $E^-$ are effective $\mathbb{Q}$-divisors without common components, and by assumption $E^+$ is non-zero.

Computing the self-intersection of $E^+$, we find:
$$ (E^+)^2 = E^+ \cdot (E^* + E^-) = (E^+ \cdot E^*) + (E^+ \cdot E^-). $$
Since $E^+$ and $E^-$ share no components, $E^+ \cdot E^- \ge 0$. Furthermore, because $E^* \cdot E_j \ge 0$ for every $j$, we have
$$ E^+ \cdot E^* = \sum_{a_i > 0} a_i (E_i \cdot E^*) \ge 0. $$
This implies $(E^+)^2 \ge 0$. However, the intersection matrix of $Z_X$ is negative definite, meaning any non-zero divisor supported on $Z_X$ must have strictly negative self-intersection. This contradiction proves that $E^+ = 0$.

Thus, $a_i \le 0$ for all $i$. We can then write $E^* = -D$ for some effective (or trivial) $\mathbb{Q}$-divisor $D \ge 0$ supported on $Z_X$, yielding:
$$ \pi^* K_S = K_X + D. $$

Now, let $C \subset X$ be an irreducible curve not contained in $Z_X$. Since $D \ge 0$ and $C \not\subset \mathrm{Supp}(D)$, we have $D \cdot C \ge 0$. Since $C \not\subset Z_X$, the curve $C$ is neither rational nor elliptic \cite[Proposition 4.10]{BDET}. Since $X$ is a minimal surface of general type, the only irreducible curves satisfying $K_X \cdot C = 0$ are $(-2)$-curves, which are rational. Therefore, $K_X \cdot C > 0$, yielding:
$$ (\pi^* K_S) \cdot C = K_X \cdot C + D \cdot C > 0. $$
The vanishing $(\pi^* K_S) \cdot E_j = 0$ holds by construction.

Finally, for the self-intersection, we use the defining relation $(\pi^* K_S) \cdot D = 0$ to compute:
$$
(\pi^* K_S)^2 = (\pi^* K_S) \cdot (K_X + D) = (\pi^* K_S) \cdot K_X = (K_X + D) \cdot K_X = K_X^2 + D \cdot K_X.
$$
Since $K_X$ is nef and $D \ge 0$, we have $D \cdot K_X \ge 0$. Furthermore, because $K_X$ is both nef and big, we have $K_X^2 > 0$. Consequently:
$$
(\pi^* K_S)^2 \ge K_X^2 > 0.
$$
For the last assertion, recall that $X$ is projective, so that a $\mathbb{Q}$-divisor class which is non-negative on every curve is nef, by Kleiman's criterion; being nef with positive self-intersection, $\pi^* K_S$ is big, and its null locus is the union of the curves on which it has degree zero.
\end{proof}

\begin{rem}
The positivity statements of Theorem \ref{thm:mumford_ample} hold for the contraction $\pi' \colon X' \to S$ of $Z_{X'}$ on any smooth model $X'$: if $\nu \colon X' \to X$ is the morphism to the minimal model, then $\pi \circ \nu$ contracts exactly $Z_{X'}$ by Proposition \ref{prop:main_rigidity}, so that $\pi' = \pi \circ \nu$ up to an isomorphism of $S$, and ${\pi'}^* K_S = \nu^*(\pi^* K_S)$ by the uniqueness of the Mumford pullback; one then concludes by the projection formula, since the curves not contracted by $\pi'$ are the strict transforms of the curves not contained in $Z_X$.
\end{rem}

\begin{rem}\label{rem:canonical_model}
Let $X$ be the minimal model of the bimeromorphic class of $S$, and let $X \to X_{\mathrm{can}}$ be the contraction of the $(-2)$-curves of $X$ onto its canonical model. The $(-2)$-curves are rational, hence contained in $Z_X$, so that $\pi$ factors as
$$ X \to X_{\mathrm{can}} \to S. $$

Thus $S$ is a further contraction of the canonical model, and $S \simeq X_{\mathrm{can}}$ if and only if $Z_X$ consists of $(-2)$-curves only. In this case $S$ has only rational double points, and $K_S$ is ample in the usual sense.

Theorem \ref{thm:mumford_ample} can thus be regarded as the numerical version of this fact, when the other curves of $Z_X$ are contracted as well.
\end{rem}

\begin{cor}\label{cor:QGorenstein}
Let $S$ be a K\"ahler hyperbolic model. If $S$ is $\mathbb{Q}$-Gorenstein, then $K_S$ is an ample $\mathbb{Q}$-Cartier divisor. In particular, $S$ is projective, and hence a K\"ahler space.
\end{cor}

\begin{proof}
Let $m > 0$ be an integer such that $m K_S$ is Cartier, and let $\mathcal{L} = \mathcal{O}_S(m K_S)$. Let $\pi \colon X \to S$ be the minimal resolution. The line bundles $\pi^* \mathcal{L}$ and $\mathcal{O}_X(m K_X)$ are isomorphic on $X \setminus Z_X \simeq S \setminus \mathrm{Sing}(S)$.

We claim that $\pi^* \mathcal{L} \simeq \mathcal{O}_X(m K_X + D')$ for some divisor $D' = \sum_i b_i E_i$ supported on $Z_X$, with integer coefficients. Let $V$ be a Stein neighborhood of a singular point $p$ of $S$ on which $\mathcal{L}$ is trivial, generated by a section $\sigma$, which we regard as a nowhere vanishing $m$-canonical form on $V \setminus \{p\}$. By Grauert's direct image theorem, $\pi_* \mathcal{O}_X(mK_X)$ is a coherent sheaf on $S$, which is non-zero at $p$ since it is torsion free and of rank one; therefore, up to shrinking $V$, there exists a non-zero holomorphic section $\tau$ of $\mathcal{O}_X(mK_X)$ on $\pi^{-1}(V)$. On $V \setminus \{p\}$ we can write $\tau = h \sigma$, where $h$ is a holomorphic function on $V \setminus \{p\}$, which extends holomorphically to $V$ since $S$ is normal. Thus $\pi^*\sigma = \tau / (h \circ \pi)$ is a meromorphic section of $\mathcal{O}_X(mK_X)$ on $\pi^{-1}(V)$, without zeroes or poles outside $\pi^{-1}(p)$, and the claim follows.

Since $\pi^* \mathcal{L}$ is trivial in a neighborhood of $Z_X$, the divisor $m K_X + D'$ has degree zero on every $E_j$; so does $m(K_X + D) = m \, \pi^* K_S$, by definition of the Mumford pullback, and therefore the divisor $D' - mD$, which is supported on $Z_X$, is orthogonal to every $E_j$. By negative definiteness, $D' = mD$. In other words, the usual pullback of the Cartier divisor $m K_S$ coincides with $m$ times its Mumford pullback,
$$ \pi^*(m K_S) = m K_X + D' = m (K_X + D) = m \, \pi^* K_S, $$
so that the usual intersection numbers of $m K_S$, computed on $X$ via the projection formula, are $m$ times the Mumford ones; this justifies the remark made before Theorem \ref{thm:mumford_ample}. By Theorem \ref{thm:mumford_ample} we get $(m K_S)^2 = m^2 K_S^2 > 0$ and $(m K_S) \cdot \Gamma = m \, K_S \cdot \Gamma > 0$ for every irreducible curve $\Gamma \subset S$.

Now, $S$ is a normal compact Moishezon surface, $X$ being projective, hence a proper algebraic space of dimension two over $\mathbb{C}$ \cite[Theorem 7.3]{Artin}, and the Nakai--Moishezon criterion holds for proper algebraic spaces \cite[Theorem 3.11]{Kollar}. Therefore the Cartier divisor $m K_S$, \textsl{i.e.} the line bundle $\mathcal{L}$, is ample.
\end{proof}

\begin{rem}\label{rem:nonQGorenstein}
All the examples of K\"ahler hyperbolic models we are aware of are $\mathbb{Q}$-Gorenstein, see Examples \ref{ex:double_covers} and \ref{ex:toroidal}.

We nevertheless expect that K\"ahler hyperbolic models whose canonical divisor is not $\mathbb{Q}$-Cartier do exist. Such an example would show that the Mumford-ampleness of Theorem \ref{thm:mumford_ample} cannot be replaced, in general, by ampleness in the usual sense, and that the K\"ahler property of $S$ is not always a consequence of Corollary \ref{cor:QGorenstein}, which is the motivation for the analysis of Section \ref{sec:kahler}.
\end{rem}

\begin{rem}[Further contractions of the model]\label{rem:further_contractions}
The properties of the K\"ahler hyperbolic model established so far do not characterize it: they are shared by every normal surface $S$ which contracts degeneracy sets in the sense of Definition \ref{def:degeneracy_contracting}, \textsl{i.e.} by every further contraction of the model (Proposition \ref{prop:degeneracy_contracting}).

Indeed, let $\pi \colon X \to S$ be the minimal resolution of such a surface, so that $Z_X \subset \mathrm{Exc}(\pi)$. The $(-1)$-curves of $X$ are rational, hence contained in $Z_X \subset \mathrm{Exc}(\pi)$; since a minimal resolution contracts no $(-1)$-curve, $X$ is the minimal model of its bimeromorphic class.

Define the Mumford pullback $\pi^* K_S$ as above, with $\mathrm{Exc}(\pi)$ in place of $Z_X$. The proof of Theorem \ref{thm:mumford_ample} goes through without changes, since an irreducible curve not contained in $\mathrm{Exc}(\pi)$ is not contained in $Z_X$, hence it is not a $(-2)$-curve: the class $\pi^* K_S$ is nef and big, with null locus $\mathrm{Exc}(\pi)$, so that $K_S$ is Mumford-ample.

The same holds for the proof of Corollary \ref{cor:QGorenstein}: if $S$ is $\mathbb{Q}$-Gorenstein, then $K_S$ is ample. Finally, $S$ is Kobayashi hyperbolic, by the argument of Proposition \ref{prop:kobayashi}: a non-constant entire curve in $S$ would lift to $X$, where its image is contained in $Z_X \subset \mathrm{Exc}(\pi)$.

For instance, let $S$ be the surface of Example \ref{ex:diagonal}, obtained from $X = C \times C$ by contracting the diagonal $\Delta$, where $C$ is a curve of genus $g \ge 2$. Let $\omega$ be the fundamental normalized bidifferential of the second kind of $C$ \cite[Corollary 2.6]{Fay}. It is a meromorphic section of $p_1^* K_C \otimes p_2^* K_C \simeq K_X$, holomorphic outside $\Delta$, and in the local coordinates $x, y$ around a point of $\Delta$ induced on the two factors by one and the same local coordinate of $C$ it is of the form
$$ \omega = \Big( \frac{1}{(x - y)^2} + h(x, y) \Big)\, dx\, dy, $$
with $h$ holomorphic. Hence $\omega$ has a double pole along $\Delta$ and no zeroes in a neighborhood of $\Delta$.

Thus $\mathcal{O}_X(K_X + 2\Delta)$ is trivial near $\Delta$, so that $K_S$ is Cartier and $\pi^* K_S = K_X + 2\Delta$. Indeed, $\omega$ restricts to a nowhere vanishing holomorphic $2$-form on $U \setminus \Delta \simeq V \setminus \{p\}$, where $V$ is a neighborhood of the singular point $p$ of $S$ and $U = \pi^{-1}(V)$; since $S$ is normal, this trivializes the reflexive sheaf $\mathcal{O}_S(K_S)$ on $V$. Accordingly,
$$ (K_X + 2\Delta) \cdot \Delta = (4g - 4) + 2(2 - 2g) = 0. $$
By the above, $K_S$ is ample. Therefore $X$ and $S$ are two non-isomorphic normal surfaces in the same bimeromorphic class, both Kobayashi hyperbolic and with ample canonical divisor.

What singles out the K\"ahler hyperbolic model among the surfaces which contract degeneracy sets is thus the universal property of Proposition \ref{prop:universal}, together with the fact that the null locus of $\pi^* K_S$ is exactly $Z_X$.
\end{rem}

\section{The K\"ahler property of the model}\label{sec:kahler}

A K\"ahler hyperbolic model $S$ is a normal compact complex surface, hence with at most isolated singularities, obtained by contracting $Z_X = \bigcup_i E_i$ on a smooth weakly K\"ahler hyperbolic surface $X$.

We now ask whether $S$ is a \emph{K\"ahler space} in the sense of Grauert and Moishezon: there exists an open covering $\{V_j\}$ of $S$ and a system of smooth strictly plurisubharmonic functions $u_j$ on $V_j$ (via local embeddings) such that $u_j - u_k$ is pluriharmonic on each overlap $V_j \cap V_k$; the forms $i\partial\bar\partial u_j$ then glue to a K\"ahler form on $S$. Here, as in \cite[\S 2]{Vajaitu}, a function on a complex space is said to be \emph{pluriharmonic} if it is locally the real part of a holomorphic function.

By Corollary \ref{cor:QGorenstein} the answer is positive whenever $S$ is $\mathbb{Q}$-Gorenstein, so that the question is relevant only in the presence of non-$\mathbb{Q}$-Gorenstein singularities.

\subsection{Fujiki's criterion}\label{sec:fujiki}

We recall the criterion of Fujiki \cite{Fujiki1983}, which holds for an arbitrary resolution of a normal compact surface; we state it for the minimal resolution $\pi \colon X \to S$ of a K\"ahler hyperbolic model, so that $\mathrm{Exc}(\pi) = Z_X$ by Theorem \ref{thm:mumford_ample}. Let $p_1, \dots, p_r$ be the singular points of $S$, and for each $\ell$ let
$$ Z_\ell = \pi^{-1}(p_\ell)_{\mathrm{red}} = \bigcup_{i} E_i^{(\ell)}. $$
Since $X$ contains no $(-1)$-curves, no connected component of $Z_X$ is contracted to a smooth point of $S$, so that $Z_1, \dots, Z_r$ are exactly the connected components of $Z_X$.

Let $U_\ell \subset X$ be a tubular neighborhood of $Z_\ell$ in the sense of \cite[(2.0)]{Fujiki1983}, \textsl{i.e.} a relatively compact open neighborhood with smooth strongly pseudoconvex boundary which retracts by deformation onto $Z_\ell$; we take the $U_\ell$'s pairwise disjoint.

Being a connected, relatively compact open subset of $X$ with smooth strongly pseudoconvex boundary, each $U_\ell$ is a non-compact, strongly $1$-convex complex manifold of dimension two: if $\rho$ is a defining function of $U_\ell$ which is strictly plurisubharmonic near $\partial U_\ell$, then $-1/\rho$, suitably modified on a compact subset of $U_\ell$, is a smooth exhaustion function which is strictly plurisubharmonic outside a compact subset. Hence, for every coherent analytic sheaf $\mathcal{F}$ on $U_\ell$, the group $H^1(U_\ell, \mathcal{F})$ is finite dimensional and
$$ H^2(U_\ell, \mathcal{F}) = 0. $$
The first statement is due to Andreotti and Grauert \cite[Th\'eor\`eme 14]{AG}, the second one to Siu \cite[Main Theorem]{Siu}; see also \cite[Chapter IX, Theorem 4.10 and Corollary 4.15]{Demailly} for both.

The same holds for any neighborhood of this kind of a connected compact curve in a smooth complex surface, and we shall use these two facts repeatedly in the sequel.

Denote by $\mathcal{P}_X$ the sheaf of germs of pluriharmonic functions on $X$, fitting into the exact sequence
$$ 0 \to \mathbb{R} \to \mathcal{O}_X \xrightarrow{\varrho} \mathcal{P}_X \to 0, \qquad \varrho(g) = -\mathrm{Im}(g), $$
which on $U_\ell$ yields the exact sequence
$$ H^1(U_\ell, \mathbb{R}) \xrightarrow{e_\ell} H^1(U_\ell, \mathcal{O}_X) \xrightarrow{d_\ell} H^1(U_\ell, \mathcal{P}_X) \xrightarrow{\delta_\ell} H^2(U_\ell, \mathbb{R}), $$
in which $\delta_\ell$ is surjective, since $H^2(U_\ell, \mathcal{O}_X) = 0$. If $U'_\ell \subset U_\ell$ is a smaller tubular neighborhood, the restriction maps
$$ H^i(U_\ell, \mathbb{R}) \to H^i(U'_\ell, \mathbb{R}), \qquad H^i(U_\ell, \mathcal{O}_X) \to H^i(U'_\ell, \mathcal{O}_X), \qquad i = 1, 2, $$
are isomorphisms \cite[(2.0)(a)]{Fujiki1983}, hence so is $H^1(U_\ell, \mathcal{P}_X) \to H^1(U'_\ell, \mathcal{P}_X)$ by the five lemma; thus nothing in what follows depends on the choice of the $U_\ell$'s, which we shall freely shrink.
For $X$ smooth, compact and K\"ahler one has, by the $\partial\bar\partial$-lemma, the identification $H^1(X, \mathcal{P}_X) \simeq H^{1,1}(X, \mathbb{R})$, under which the K\"ahler class $\{\alpha\}$ of a K\"ahler form $\alpha$ corresponds to $[\alpha]$; restriction gives $\{\alpha\}_\ell \in H^1(U_\ell, \mathcal{P}_X)$, which depends therefore only on the cohomology class $[\alpha]$. More generally, we denote by $\{\beta\}_\ell \in H^1(U_\ell, \mathcal{P}_X)$ the restriction of any class $\beta \in H^{1,1}(X, \mathbb{R})$.

Following Fujiki, we let $H(Z_\ell) \subset H^1(U_\ell, \mathcal{P}_X)$ be the real subspace generated by the refined Chern classes $\hat{c}([E_i^{(\ell)}])$ of the components, and recall the direct sum decomposition (\cite[Proposition 3]{Fujiki1983})
$$ H^1(U_\ell, \mathcal{P}_X) = H(Z_\ell) \oplus \mathrm{Im}(d_\ell). $$
Fujiki's criterion (\cite[Proposition 4]{Fujiki1983}) states that $S$ is a K\"ahler space if and only if $X$ is K\"ahler \emph{and} there exists a K\"ahler form $\alpha$ on $X$ whose local K\"ahler class satisfies $\{\alpha\}_\ell \in H(Z_\ell)$ for every $\ell$.

\begin{rem}[The refined Chern class]\label{rem:refined_chern}
The classes $\hat{c}([E_i^{(\ell)}])$ generating $H(Z_\ell)$ deserve a word of explanation, the notion being less standard than the ordinary Chern class. The sheaf $\mathcal{P}_X$ is the natural place for K\"ahler classes: a K\"ahler form presented by local potentials $u_j$ with $u_j - u_k$ pluriharmonic on the overlaps is precisely a \v{C}ech $1$-cocycle with values in $\mathcal{P}_X$, whence its class $\{\alpha\} \in H^1(\cdot, \mathcal{P}_X)$.

Line bundles yield classes in the very same group, as follows (see \cite[(2.0)(b)]{Fujiki1983}). Since $\log|g|$ is pluriharmonic whenever $g$ is a nowhere-vanishing holomorphic function, there is a morphism of sheaves
$$ \varrho^* \colon \mathcal{O}_X^* \to \mathcal{P}_X, \qquad \varrho^*(g) = -\tfrac{1}{2\pi}\log|g|, $$
and the induced map on cohomology
$$ \hat{c} \colon \mathrm{Pic}(U_\ell) = H^1(U_\ell, \mathcal{O}_X^*) \to H^1(U_\ell, \mathcal{P}_X) $$
assigns to a line bundle $L$ its \emph{refined Chern class} $\hat{c}(L)$; applied to the components $[E_i^{(\ell)}]$ it produces the generators of $H(Z_\ell)$.

Concretely, on the smooth $U_\ell$ one has the isomorphism
$$ H^1(U_\ell, \mathcal{P}_X) \simeq \{\text{real closed } (1,1)\text{-forms on } U_\ell\} \,\big/\, i\partial\bar\partial\, C^\infty(U_\ell), $$
under which the refined Chern class $\hat{c}(L)$ is represented, up to a sign and a normalizing constant depending on the conventions, by the Chern curvature form $\tfrac{i}{2\pi}\Theta_h(L)$ of \emph{any} Hermitian metric $h$ on $L$, taken modulo $i\partial\bar\partial$: changing $h$ alters the curvature by $i\partial\bar\partial$ of a function, so the class is well defined and independent of $h$. (With the conventions of \cite{Fujiki1983}, $\hat{c}(L)$ is actually represented by $-\tfrac{i}{2\pi}\Theta_h(L)$, see \cite[Lemma 4]{Fujiki1983}. Signs and normalizing constants play no role in the sequel, where only the subspaces $H(Z_\ell)$ and the vanishing of certain classes matter.)

Thus $\hat{c}(L)$ refines the ordinary real Chern class $c(L)$ precisely by remembering the curvature form \emph{up to} $i\partial\bar\partial$, rather than only up to de Rham cohomology: one has $\delta_\ell(\hat{c}(L)) = c(L)$, up to a sign depending on the conventions \cite[(2.0)(b)]{Fujiki1983}.

The morphism $\varrho^*$ is surjective, and its kernel is the constant sheaf $U(1)$, so that there is an exact sequence
\begin{equation}\label{eq:flat}
H^1(U_\ell, U(1)) \to \mathrm{Pic}(U_\ell) \xrightarrow{\hat{c}} H^1(U_\ell, \mathcal{P}_X).
\end{equation}
In other words, $\hat{c}(L) = 0$ if and only if $L$ is a \emph{unitary flat} line bundle on $U_\ell$ (equivalently, $L$ admits a Hermitian metric with identically zero curvature on $U_\ell$).

The datum forgotten by $\delta_\ell$, namely $\ker \delta_\ell = \mathrm{Im}(d_\ell)$, is the image of $H^1(U_\ell, \mathcal{O}_X)$ --- a $\mathrm{Pic}^0$-type (``transcendental'') invariant of the singularity, invisible to the topological Chern class. It is exactly this datum that the obstruction map $\Phi$ below detects.
\end{rem}

We reformulate Fujiki's condition intrinsically. Let
$$ \mathrm{pr}_\ell \colon H^1(U_\ell, \mathcal{P}_X) \to \mathrm{Im}(d_\ell) $$
be the projection along $H(Z_\ell)$, and define the linear map
$$ \Phi \colon H^{1,1}(X, \mathbb{R}) \longrightarrow \bigoplus_{\ell=1}^r \mathrm{Im}(d_\ell), \qquad \Phi(\beta) = \bigoplus_{\ell=1}^r \mathrm{pr}_\ell(\{\beta\}_\ell). $$

\begin{prop}\label{prop:kahler_reduction}
Let $S$ be a K\"ahler hyperbolic model with minimal resolution $\pi \colon X \to S$, and let $\mathcal{K}_X \subset H^{1,1}(X, \mathbb{R})$ be the K\"ahler cone of $X$. Then $S$ is a K\"ahler space if and only if
$$ \mathcal{K}_X \cap \ker \Phi \neq \emptyset. $$
\end{prop}

\begin{proof}
Since $X$ is weakly K\"ahler hyperbolic (Remark \ref{rem:bimeromorphic_projective}) it is in particular K\"ahler, so the first condition in Fujiki's criterion is satisfied.

For a K\"ahler form $\alpha$ on $X$, the condition $\{\alpha\}_\ell \in H(Z_\ell)$ holds for every $\ell$ if and only if $\mathrm{pr}_\ell(\{\alpha\}_\ell) = 0$ for every $\ell$, \textsl{i.e.} if and only if $[\alpha] \in \ker \Phi$. As the K\"ahler classes are exactly the elements of $\mathcal{K}_X$, Fujiki's criterion becomes the existence of a class in $\mathcal{K}_X \cap \ker \Phi$.
\end{proof}

\begin{rem}\label{rem:obstruction_size}
Since $e_\ell$ is injective (\cite[Lemma 6]{Fujiki1983}), the obstruction space at $p_\ell$ has real dimension
$$ \dim_{\mathbb{R}} \mathrm{Im}(d_\ell) = \dim_{\mathbb{R}} H^1(U_\ell, \mathcal{O}_X) - \dim_{\mathbb{R}} \mathrm{Im}(e_\ell) = 2\, p_g(p_\ell) - b_1(Z_\ell), $$
where
$$ p_g(p_\ell) = \dim_{\mathbb{C}} (R^1\pi_* \mathcal{O}_X)_{p_\ell} = \dim_{\mathbb{C}} H^1(U_\ell, \mathcal{O}_X) $$
is the geometric genus of the singularity (\textsl{cf.} \cite[(2.0)(a)]{Fujiki1983}) and $b_1(Z_\ell) = \dim_{\mathbb{R}} H^1(Z_\ell, \mathbb{R})$.

Consequently $\ker \Phi$ is a linear subspace of $H^{1,1}(X, \mathbb{R})$ of real codimension at most
$$ \sum_{\ell} \big(2\, p_g(p_\ell) - b_1(Z_\ell)\big). $$

By \cite[Proposition 6]{Fujiki1983}, the contribution at $p_\ell$ vanishes precisely when the singularity is \emph{nondegenerate} in the sense of Fujiki, \textsl{i.e.} when $b_1(Z_\ell) = 2\, p_g(p_\ell)$.

By \cite[Proposition 7]{Fujiki1983}, this happens if and only if the singularity is pararational in the sense of Brenton, \textsl{i.e.} if and only if, for one (equivalently, for every) resolution $\tilde\pi \colon \tilde X \to S$ whose exceptional divisor $A = \tilde\pi^{-1}(p_\ell)_{\mathrm{red}}$ over $p_\ell$ has simple normal crossings, (1) the dual graph $\Gamma_A$ of $A$ contains no cycles and (2) $R^1 \tilde\pi_* \mathcal{I}_A = 0$, where $\mathcal{I}_A$ is the ideal sheaf of $A$ with its reduced structure.

More precisely, let $\tilde U_\ell$ be a tubular neighborhood of $A$ in $\tilde X$, in the above sense, and recall that $p_g(p_\ell)$ and $b_1(Z_\ell) = b_1(A)$ do not depend on the resolution. Since
$$ b_1(A) = b_1(\Gamma_A) + 2 \sum_i g(A_i), \qquad h^1(A, \mathcal{O}_A) = b_1(\Gamma_A) + \sum_i g(A_i), $$
where the $g(A_i)$'s are the genera of the (smooth) components of $A$, the exact sequence
$$ 0 \to H^1(\tilde U_\ell, \mathcal{I}_A) \to H^1(\tilde U_\ell, \mathcal{O}_{\tilde X}) \to H^1(A, \mathcal{O}_A) \to 0 $$
of \cite[proof of Proposition 7]{Fujiki1983} gives
$$ \dim_{\mathbb{R}} \mathrm{Im}(d_\ell) = 2\, h^1(\tilde U_\ell, \mathcal{I}_A) + b_1(\Gamma_A). $$
We stress that there are therefore two independent sources of degeneracy: the cycles in the dual graph, and the group $H^1(\tilde U_\ell, \mathcal{I}_A)$.

For instance, if $Z_\ell = A$ is a smooth curve of genus $g$ (so that we can take $\tilde X = X$), then $H^1(U_\ell, \mathcal{I}_A)$ surjects onto
$$ H^1(A, \mathcal{I}_A / \mathcal{I}_A^2) = H^1(A, N_A^{-1}), $$
since $H^2(U_\ell, \mathcal{I}_A^2) = 0$, and
$$ h^1(A, N_A^{-1}) = h^0(A, K_A \otimes N_A) \ge g - 1 + A^2 $$
by Riemann--Roch, which is positive as soon as $-A^2 \le g - 2$.

But $H^1(\tilde U_\ell, \mathcal{I}_A)$ can be non-zero also for trees of rational curves, see Example \ref{ex:double_covers}.
\end{rem}

\begin{cor}\label{cor:nondegenerate_kahler}
If every singular point of $S$ is a nondegenerate singularity in the sense of Fujiki --- in particular, if each is either a rational singularity or a simple-elliptic singularity --- then $S$ is a K\"ahler space.
\end{cor}

\begin{proof}
If $p_\ell$ is nondegenerate, then $\mathrm{Im}(d_\ell) = 0$ by Remark \ref{rem:obstruction_size}. This is the case for a rational singularity, since then $p_g(p_\ell) = 0$ and $H^1(U_\ell, \mathcal{O}_X) = 0$. For a simple-elliptic singularity $Z_\ell$ is a single smooth elliptic curve, which is nondegenerate by \cite[Example, p.~112]{Fujiki1983}; here $p_g(p_\ell) = 1$ and $b_1(Z_\ell) = 2$, so again $\dim_{\mathbb{R}} \mathrm{Im}(d_\ell) = 2 - 2 = 0$.

If all the singular points are nondegenerate we thus have $\Phi = 0$, hence $\ker \Phi = H^{1,1}(X, \mathbb{R}) \supset \mathcal{K}_X$, and the conclusion follows from Proposition \ref{prop:kahler_reduction}.
\end{proof}

\begin{rem}\label{rem:projectivity_insufficient}
It is tempting to argue that, since $X$ is projective (being weakly K\"ahler hyperbolic, \textsl{cf.} \cite[Theorem 4.1]{BDET}), one may simply take $[\alpha] = c_1(H)$ for an ample $H$ and conclude that $\{\alpha\}_\ell \in H(Z_\ell)$ because it is a Chern class.

This is not correct: the subspace $H(Z_\ell)$ is generated only by the classes $\hat{c}([E_i^{(\ell)}])$ of the exceptional components, whereas two line bundles on $U_\ell$ with the same image in $H^2(U_\ell, \mathbb{R})$ differ by an element of $\mathrm{Pic}^0(U_\ell)$, the image of $H^1(U_\ell, \mathcal{O}_X)$ in $\mathrm{Pic}(U_\ell)$, since $H^2(U_\ell, \mathbb{Z}) \simeq H^2(Z_\ell, \mathbb{Z})$ is torsion free; the refined Chern class of this element lies in $\mathrm{Im}(d_\ell)$ and, by \eqref{eq:flat}, is non-zero unless the element is unitary flat.

Thus $\Phi$ does not vanish on $\mathrm{NS}(X)_{\mathbb{R}}$ in general: it detects exactly the part of $\mathrm{Pic}^0(U_\ell)$ which is not unitary flat, and there is no such part precisely at the nondegenerate points.

This is also the structural reason why contracting a merely negative-definite configuration on a projective surface need not produce a K\"ahler space --- negativity guarantees the contraction as a normal complex space, but not the K\"ahler property, see Example \ref{ex:nonkahler} below.
\end{rem}

\subsection{A reformulation on the orthogonal of \texorpdfstring{$Z_X$}{Z\_X}}

Let $\pi \colon X \to S$ be as in Proposition \ref{prop:kahler_reduction}, with $Z_X = \bigcup_{i=1}^n E_i$. Set
$$ Z_X^\perp := \{ \beta \in H^{1,1}(X, \mathbb{R}) \mid \beta \cdot E_i = 0 \text{ for all } i \}, $$
so that
$$ H^{1,1}(X, \mathbb{R}) = Z_X^\perp \oplus \bigoplus_i \mathbb{R}[E_i] $$
by Lemma \ref{lem:negdef}, and define
$$ \mathcal{C}_S := \{ \beta \in H^{1,1}(X, \mathbb{R}) \mid \beta \text{ is nef and big, and } \mathrm{Null}(\beta) = Z_X \} \subset Z_X^\perp. $$
The set $\mathcal{C}_S$ should be thought of as the pullback of the ``numerical K\"ahler cone'' of $S$. It is a convex cone: if $\beta_1, \beta_2 \in \mathcal{C}_S$, then $\beta_1 + \beta_2$ is nef and big, and an irreducible curve $C \subset X$ satisfies $(\beta_1 + \beta_2) \cdot C = 0$ if and only if $\beta_1 \cdot C = \beta_2 \cdot C = 0$, \textsl{i.e.} if and only if $C \subset Z_X$. Moreover, it is non-empty: it contains every $[\theta_0] \in \mathcal{W}_X$ with $\mathrm{Null}([\theta_0]) = Z_X$ as well as, by Theorem \ref{thm:mumford_ample}, the rational class $\pi^* K_S = K_X + D$.

We shall need a $\mathbb{Q}$-divisor $F = \sum_i c_i E_i$ supported on $Z_X$ with $c_i > 0$ for all $i$ and $F \cdot E_j < 0$ for all $j$.

Such a divisor exists: by negative definiteness there is a unique $\mathbb{Q}$-divisor $F$ supported on $Z_X$ such that $F \cdot E_j = -1$ for all $j$; the argument given in the proof of Theorem \ref{thm:mumford_ample}, applied to $-F$, shows that $c_i \ge 0$ for all $i$, and if $c_i = 0$ for some $i$ then
$$ F \cdot E_i = \sum_{j \ne i} c_j \, E_j \cdot E_i \ge 0, $$
which is absurd (see also \cite[Lemma 4.10]{LauferBook}).

\begin{lem}\label{lem:kodaira}
Let $F$ be as above. Then for every $\beta \in \mathcal{C}_S$ the class $\beta - \varepsilon [F]$ is K\"ahler for all sufficiently small $\varepsilon > 0$. Moreover, $\mathcal{C}_S$ is open in $Z_X^\perp$.
\end{lem}

\begin{proof}
By a theorem of Buchdahl \cite[Corollary 15]{Buchdahl} and Lamari \cite[Th\'eor\`eme 5.3]{Lamari}, a class $\gamma \in H^{1,1}(X, \mathbb{R})$ is K\"ahler if and only if $\gamma^2 > 0$, $\gamma \cdot C > 0$ for every irreducible curve $C \subset X$, and $\gamma \cdot \kappa > 0$ for some K\"ahler class $\kappa$.

Since $\beta$ is big, there exists a K\"ahler class $\kappa$ such that $\beta - \kappa$ is pseudoeffective. Let
$$ \beta - \kappa = P + N $$
be its Zariski decomposition, where $N = \sum_{k=1}^s \lambda_k C_k$ is an effective $\mathbb{R}$-divisor and $P$ is a nef class. Since $\beta - \kappa$ is a real class, which in general is not the class of an $\mathbb{R}$-divisor, we use here the divisorial Zariski decomposition of Boucksom \cite[Definition 3.7]{Boucksom}, which is defined for every pseudoeffective real $(1,1)$-class on a compact K\"ahler manifold and, on a surface, coincides with the classical Zariski decomposition \cite[Theorem 4.8]{Boucksom}: the divisor $N$ has finitely many components \cite[Theorem 3.12]{Boucksom}, and $P$ is modified nef \cite[Proposition 3.8]{Boucksom}, hence nef, the two notions being equivalent on a surface \cite[Theorem 4.1]{Boucksom}.

Thus, $\beta \cdot C \ge \kappa \cdot C$ for every irreducible curve $C \notin \{C_1, \dots, C_s\}$. Fix $M > 0$ such that $M \kappa - [F]$ is a K\"ahler class, so that $F \cdot C < M \kappa \cdot C$ for every curve $C$.

Set $\gamma_\varepsilon = \beta - \varepsilon [F]$. For $0 < \varepsilon < 1/M$ and $C \notin \{C_1, \dots, C_s\}$ we get
$$ \gamma_\varepsilon \cdot C > (1 - \varepsilon M) \kappa \cdot C > 0. $$
For $C = C_k \not\subset Z_X$ we have $\beta \cdot C_k > 0$ since $\mathrm{Null}(\beta) = Z_X$, so that $\gamma_\varepsilon \cdot C_k > 0$ for $\varepsilon$ small; for $C = E_j$ we have $\gamma_\varepsilon \cdot E_j = - \varepsilon F \cdot E_j > 0$.

Finally,
$$ \gamma_\varepsilon^2 = \beta^2 + \varepsilon^2 F^2, \qquad \gamma_\varepsilon \cdot \kappa = \beta \cdot \kappa - \varepsilon F \cdot \kappa $$
are positive for $\varepsilon$ small, since $\beta^2 > 0$ and $\beta \cdot \kappa \ge \kappa^2 > 0$.

For the openness, fix $\varepsilon > 0$ such that $\kappa_0 := \beta - \varepsilon [F]$ is K\"ahler, and let $\gamma \in Z_X^\perp$ be so small that $\kappa_0 + \gamma$ is K\"ahler, $(\beta + \gamma)^2 > 0$ and $(\beta + \gamma) \cdot \kappa_0 > 0$. Then
$$ \tau := \beta + \gamma = (\kappa_0 + \gamma) + \varepsilon [F] $$
satisfies $\tau \cdot E_j = 0$ for all $j$ and
$$ \tau \cdot C = (\kappa_0 + \gamma) \cdot C + \varepsilon F \cdot C > 0 $$
for every irreducible curve $C \not\subset Z_X$.

For every $t > 0$ the class $\tau + t \kappa_0$ is then K\"ahler by the Buchdahl--Lamari criterion, so that $\tau$ is nef. Since $\tau^2 > 0$, it is also big, and $\mathrm{Null}(\tau) = Z_X$.
\end{proof}

\begin{prop}\label{prop:reformulation}
Let $S$ be a K\"ahler hyperbolic model with minimal resolution \mbox{$\pi \colon X \to S$}.
\begin{enumerate}
\item One has $\Phi([E_i]) = 0$ for all $i$, and $\Phi(\beta) = \bigoplus_\ell \{\beta\}_\ell$ for every $\beta \in Z_X^\perp$. In particular,
$$ \ker \Phi = \big( \ker \Phi \cap Z_X^\perp \big) \oplus \bigoplus_i \mathbb{R} [E_i], $$
and a class $\beta \in Z_X^\perp$ belongs to $\ker \Phi$ if and only if one (hence any) smooth closed real $(1,1)$-form representing $\beta$ is $\partial\bar\partial$-exact on each $U_\ell$.
\item $S$ is a K\"ahler space if and only if $\mathcal{C}_S \cap \ker \Phi \ne \emptyset$, \textsl{i.e.} if and only if there exists a nef and big class $\beta \in H^{1,1}(X,\mathbb{R})$ with $\mathrm{Null}(\beta) = Z_X$ which is $\partial\bar\partial$-exact in a neighborhood of $Z_X$.
\end{enumerate}
Thus the K\"ahler property of $S$ amounts to the fact that the linear subspace $\ker \Phi \cap Z_X^\perp$, whose codimension in $Z_X^\perp$ is at most
$$ \sum_\ell \big( 2 p_g(p_\ell) - b_1(Z_\ell) \big), $$
meets the non-empty open convex cone $\mathcal{C}_S \subset Z_X^\perp$.
\end{prop}

\begin{proof}
(1) Under the identification $H^1(X, \mathcal{P}_X) \simeq H^{1,1}(X, \mathbb{R})$ the class $[E_i]$ corresponds, up to a non-zero constant, to $\hat{c}([E_i])$, whose restriction to $U_\ell$ belongs to $H(Z_\ell)$ if $E_i \subset Z_\ell$, and is zero otherwise, since then the line bundle $[E_i]$ is trivial on $U_\ell$. Hence $\Phi([E_i]) = 0$.

Let now $\beta \in Z_X^\perp$. The class
$$ \delta_\ell(\{\beta\}_\ell) \in H^2(U_\ell, \mathbb{R}) \simeq H^2(Z_\ell, \mathbb{R}) $$
is, up to a non-zero constant, the restriction of the de Rham class of $\beta$, which is determined by the degrees $\beta \cdot E_i$, $E_i \subset Z_\ell$, and therefore vanishes. Thus $\{\beta\}_\ell \in \ker \delta_\ell = \mathrm{Im}(d_\ell)$, and $\mathrm{pr}_\ell$ is the identity on $\mathrm{Im}(d_\ell)$.

The last assertion follows from the description of $H^1(U_\ell, \mathcal{P}_X)$ recalled in Remark \ref{rem:refined_chern}.

(2) Suppose $\beta \in \mathcal{C}_S \cap \ker \Phi$. By Lemma \ref{lem:kodaira} the class $\beta - \varepsilon [F]$ is K\"ahler for $\varepsilon > 0$ small, and it belongs to $\ker \Phi$ by (1). Hence $S$ is K\"ahler by Proposition \ref{prop:kahler_reduction}.

Conversely, let $\omega_S$ be a K\"ahler form on $S$, given by local smooth strictly plurisubharmonic potentials $u_j$ on $V_j$. Then the forms $i\partial\bar\partial (u_j \circ \pi)$ glue to a smooth closed semipositive $(1,1)$-form $\pi^* \omega_S$ on $X$, which is strictly positive on $X \setminus Z_X$. Its class $\beta$ is thus nef, and
$$ \beta^2 = \int_X (\pi^* \omega_S)^2 > 0, \qquad \beta \cdot C = \int_C \pi^* \omega_S > 0 $$
for every irreducible curve $C \not\subset Z_X$, while $\beta \cdot E_i = 0$ since $u_j \circ \pi$ is constant on $E_i$. Hence $\beta \in \mathcal{C}_S$.

Finally, shrinking $U_\ell$ so that $U_\ell \subset \pi^{-1}(V_j)$ for some $V_j \ni p_\ell$, we have $\pi^* \omega_S = i\partial\bar\partial (u_j \circ \pi)$ on $U_\ell$, so that $\beta \in \ker \Phi$ by (1).
\end{proof}

\begin{rem}\label{rem:flat}
For rational classes, Proposition \ref{prop:reformulation} and \eqref{eq:flat} read as follows: if $L$ is a line bundle on $X$ with $c_1(L) \in \mathcal{C}_S$ and $L|_{U_\ell}$ is unitary flat for every $\ell$, then $S$ is a K\"ahler space.

This should be compared with projectivity: $S$ is projective if and only if there exists such an $L$ with $L|_{U_\ell}$ \emph{holomorphically trivial} for every $\ell$ (if $L$ is trivial near $Z_X$ it descends to a line bundle on $S$, which is ample by the Nakai--Moishezon criterion as in the proof of Corollary \ref{cor:QGorenstein}; the converse is clear).

It is this gap that produces Fujiki's example of a K\"ahler non-projective normal Moishezon surface \cite[\S 4, Example]{Fujiki1983}.

A natural candidate is $L = \mathcal{O}_X(m(K_X + D))$, with $m$ sufficiently divisible: $S$ is $\mathbb{Q}$-Gorenstein if and only if some such $L$ is trivial near $Z_X$, and $S$ is K\"ahler as soon as it is unitary flat near $Z_X$.

For instance, if $Z_\ell = A$ is a smooth curve and $U_\ell$ is biholomorphic to a neighborhood of the zero section in the total space of its normal bundle $q \colon N_A \to A$, then $K_X + D$ restricts to $U_\ell$ as the pullback via $q$ of a $\mathbb{Q}$-line bundle of degree zero on $A$, which is unitary flat: no condition arises at such a point from this choice of $L$.
\end{rem}

\begin{cor}\label{cor:mixed}
Let $S$ be a K\"ahler hyperbolic model with minimal resolution $\pi \colon X \to S$. Suppose that every singular point of $S$ is either nondegenerate or $\mathbb{Q}$-Gorenstein (\textsl{i.e.} $K_S$ is $\mathbb{Q}$-Cartier in a neighborhood of it). Then $\pi^* K_S \in \mathcal{C}_S \cap \ker \Phi$. In particular, $S$ is a K\"ahler space.
\end{cor}

\begin{proof}
We already know that $\pi^* K_S = K_X + D \in \mathcal{C}_S \subset Z_X^\perp$, so that, by Proposition \ref{prop:reformulation}, we have to show that $\{\pi^* K_S\}_\ell = 0$ for every $\ell$. If $p_\ell$ is nondegenerate, this is automatic, since $\{\pi^* K_S\}_\ell \in \mathrm{Im}(d_\ell) = 0$.

If $p_\ell$ is $\mathbb{Q}$-Gorenstein, let $m > 0$ be such that $mD$ is integral and $\mathcal{O}_S(m K_S)$ is trivial on a neighborhood $V$ of $p_\ell$. As shown in the proof of Corollary \ref{cor:QGorenstein}, a generator of $\mathcal{O}_S(m K_S)|_V$ pulls back to a meromorphic section of $\mathcal{O}_X(m K_X)$ on $\pi^{-1}(V)$ without zeroes or poles outside $Z_\ell$, so that the line bundle
$$ \mathcal{O}_X\Big(m K_X + \sum_{E_i \subset Z_\ell} b_i E_i\Big) $$
is trivial on $\pi^{-1}(V)$ for some integers $b_i$.

Since both $mK_X + \sum b_i E_i$ and $m(K_X + D)$ are numerically trivial on the components of $Z_\ell$, the divisor $\sum b_i E_i$ coincides with the part of $mD$ supported on $Z_\ell$, by negative definiteness. Hence $\mathcal{O}_X(m(K_X + D))$ is trivial on $U_\ell \subset \pi^{-1}(V)$, and
$$ \{\pi^* K_S\}_\ell = \frac{1}{m} \, \{ c_1(\mathcal{O}_X(m(K_X+D))) \}_\ell = 0. $$
\end{proof}

Corollary \ref{cor:mixed} contains Corollary \ref{cor:nondegenerate_kahler} and gives a proof of the K\"ahler property in the $\mathbb{Q}$-Gorenstein case which is independent of the Nakai--Moishezon criterion for algebraic spaces used in Corollary \ref{cor:QGorenstein}.

Note that this argument gives projectivity only when all the singular points are $\mathbb{Q}$-Gorenstein. If some nondegenerate singular point is not $\mathbb{Q}$-Gorenstein, Corollary \ref{cor:QGorenstein} does not apply, and the K\"ahler property is all that Corollary \ref{cor:mixed} gives: at such a point the restriction of $\mathcal{O}_X(m(K_X + D))$ to $U_\ell$ is unitary flat, by \eqref{eq:flat} and $\mathrm{Im}(d_\ell) = 0$, but it need not be holomorphically trivial, \textsl{cf.} Remark \ref{rem:flat}.

\begin{rem}\label{rem:general_contractions}
Weak K\"ahler hyperbolicity plays no role in Fujiki's criterion, which holds for an arbitrary resolution of a normal compact surface, nor in the proofs of Proposition \ref{prop:kahler_reduction}, Lemma \ref{lem:kodaira} and Proposition \ref{prop:reformulation}: they hold \textsl{verbatim} for the contraction $\pi \colon X \to S$ of any configuration of curves $Z = \bigcup_i E_i$ with negative definite intersection matrix on a compact K\"ahler surface $X$, provided no connected component of $Z$ is contracted to a smooth point of $S$, with $\mathcal{C}_S$ the set of nef and big classes whose null locus is $Z$.

This set is non-empty also in this generality: if $\kappa$ is a K\"ahler class and $G$ is the $\mathbb{R}$-divisor supported on $Z$ such that $(\kappa + [G]) \cdot E_j = 0$ for all $j$, then $G$ is effective by the argument used above for $F$, so that $\kappa + [G]$ is non-negative on every irreducible curve, with equality exactly on the curves of $Z$, and $(\kappa + [G])^2 = \kappa^2 + \kappa \cdot G > 0$. As at the end of the proof of Lemma \ref{lem:kodaira}, for every $t > 0$ the class $\kappa + [G] + t \kappa$ is then K\"ahler by the Buchdahl--Lamari criterion, so that $\kappa + [G]$ is nef and big, with null locus $Z$.

In this generality the intersection $\mathcal{C}_S \cap \ker \Phi$ can be empty, even if $X$ is projective, as the next example shows.
\end{rem}

\begin{ex}[A non-K\"ahler contraction]\label{ex:nonkahler}
Let $B$ be a compact Riemann surface of genus $g \ge 2$, and let
$$ 0 \to K_B \to E \to \mathcal{O}_B \to 0 $$
be the non-split extension; it is unique up to isomorphism, since the group $H^1(B, K_B)$ is one-dimensional. Let $\varpi \colon X = \mathbb{P}(E) \to B$ be the projective bundle of rank one quotients of $E$, and let $A \subset X$ be the section corresponding to the quotient $E \to \mathcal{O}_B$. Then $N_A \simeq K_B^{-1}$, so that $A^2 = 2 - 2g < 0$, and the restriction of $\mathcal{O}_{\mathbb{P}(E)}(1)$ to $A$ is trivial.

Let $\pi \colon X \to S$ be the contraction of $A$: the surface $S$ is a normal compact Moishezon surface with one singular point.

We claim that $S$ is not a K\"ahler space. Indeed, $H^{1,1}(X, \mathbb{R}) = H^2(X, \mathbb{R})$ has dimension two, hence
$$ A^\perp = \mathbb{R} \, c_1(\mathcal{O}_{\mathbb{P}(E)}(1)), \qquad \mathcal{C}_S \subset \mathbb{R}_{>0} \, c_1(\mathcal{O}_{\mathbb{P}(E)}(1)). $$

If $S$ were K\"ahler, then by Remark \ref{rem:general_contractions} the class $c_1(\mathcal{O}_{\mathbb{P}(E)}(1)) \in A^\perp$ would belong to $\ker \Phi$, so that by Proposition \ref{prop:reformulation} (1) and \eqref{eq:flat} the restriction of $\mathcal{O}_{\mathbb{P}(E)}(1)$ to a tubular neighborhood $U$ of $A$, in the sense of Subsection \ref{sec:fujiki}, would be unitary flat, given by a character of $\pi_1(U) = \pi_1(A)$. This character has to be trivial, since $\mathcal{O}_{\mathbb{P}(E)}(1)|_A$ is holomorphically trivial and a unitary flat line bundle on a compact Riemann surface is holomorphically trivial only if the corresponding character is trivial. Therefore $\mathcal{O}_{\mathbb{P}(E)}(1)$ would be trivial on $U$ and, in particular, on the first infinitesimal neighborhood $2A$ of $A$.

Now, restriction of sections gives a morphism
$$ E = \varpi_* \mathcal{O}_{\mathbb{P}(E)}(1) \longrightarrow \varpi_* \big( \mathcal{O}_{\mathbb{P}(E)}(1)|_{2A} \big), $$
which is an isomorphism of extensions of $\mathcal{O}_B$ by $K_B \simeq N_A^{-1}$: on the quotients it is the identity of $\mathcal{O}_B$, and on the sub-line bundles it sends a section of $\mathcal{O}(1)$ on a fiber of $\varpi$ vanishing on $A$ to its derivative there, which is non-zero. A nowhere vanishing section of $\mathcal{O}_{\mathbb{P}(E)}(1)|_{2A}$ would thus split the extension, a contradiction.

Observe that here
$$ p_g \ge h^1(2A, \mathcal{O}_{2A}) = g + h^1(B, K_B) = g + 1, $$
because the restriction map
$$ H^1(U, \mathcal{O}_X) \to H^1(2A, \mathcal{O}_{2A}) $$
is surjective, $H^2(U, \mathcal{I}_A^2)$ being zero, while $b_1(A) = 2g$, so that the singular point of $S$ is degenerate, as it must be by \cite{Fujiki1983}.

If instead one takes the split extension $E = K_B \oplus \mathcal{O}_B$, then $E$ is globally generated, so that $\mathcal{O}_{\mathbb{P}(E)}(1)$ is globally generated and $S$ is projective (it is the normal projective cone over $B$ associated with $K_B$); thus, for the contraction of the section corresponding to $E \to \mathcal{O}_B$ in an extension of $\mathcal{O}_B$ by $K_B$, the properties of being K\"ahler, of being projective, and the splitting of the extension are all equivalent.
\end{ex}

\subsection{Maps to K\"ahler spaces and semiample classes}\label{sec:maps}

The following consequence of Proposition \ref{prop:reformulation} covers all the examples of weakly K\"ahler hyperbolic surfaces for which we are able to determine $Z_X$.

\begin{cor}\label{cor:maps}
Let $S$ be a K\"ahler hyperbolic model with minimal resolution $\pi \colon X \to S$. Suppose that there exists a holomorphic map $f \colon X \to T$ to a K\"ahler space $T$ such that an irreducible curve $C \subset X$ is contracted by $f$ if and only if $C \subset Z_X$. Then $S$ is a K\"ahler space. If moreover $T$ is projective, then so is $S$.

In particular, this is the case if $T$ is a compact K\"ahler hyperbolic manifold, $f \colon X \to T$ is generically finite onto its image, and every irreducible curve contracted by $f$ is contained in $Z_X$ (for instance, if every such curve is rational or elliptic). In this case $S$ is projective.
\end{cor}

\begin{proof}
Let $\omega_T$ be a K\"ahler form on $T$ and let $\beta$ be the class of the smooth closed semipositive form $f^* \omega_T$. Then $\beta$ is nef, and for an irreducible curve $C \subset X$ one has
$$ \beta \cdot C = \int_C f^* \omega_T = 0 $$
if and only if $C$ is contracted by $f$, if and only if $C \subset Z_X$. Moreover $\dim f(X) = 2$, otherwise $X$ would be covered by curves contracted by $f$; hence
$$ \beta^2 = \int_X (f^* \omega_T)^2 > 0. $$
Therefore $\beta \in \mathcal{C}_S$.

Each $Z_\ell$ being connected, $f(Z_\ell)$ is a point $t_\ell \in T$; if $\omega_T = i\partial\bar\partial u$ on a neighborhood $V$ of $t_\ell$, then $f^* \omega_T = i\partial\bar\partial (u \circ f)$ on $f^{-1}(V)$, which contains $U_\ell$ if the latter is chosen small enough. Thus $\beta \in \mathcal{C}_S \cap \ker \Phi$ and we conclude by Proposition \ref{prop:reformulation}.

If $T$ is projective, we may take for $\omega_T$ the restriction of a Fubini--Study form under a projective embedding of $T$, so that $\beta$ is a positive multiple of $c_1(L)$, with $L = f^* \mathcal{O}_T(1)$, and $c_1(L) \in \mathcal{C}_S$. Since $L$ is holomorphically trivial on $f^{-1}(V)$, for $V$ small, $S$ is projective by Remark \ref{rem:flat}.

For the second part, let $\omega_T$ be a K\"ahler form on $T$ with a bounded primitive on the universal cover. The class of $f^* \omega_T$ is nef, it is big since $f$ is generically finite onto its image, and the pullback of $f^* \omega_T$ to the universal cover of $X$ has a bounded primitive by \cite[Lemma 2.28]{BDET} (\textsl{cf.} also \cite[Proposition 2.29]{BDET}).

Hence $[f^* \omega_T] \in \mathcal{W}_X$ and $Z_X \subset \mathrm{Null}([f^* \omega_T])$, which is the union of the curves contracted by $f$. Together with the hypothesis this shows that $f$ contracts exactly the curves in $Z_X$, and the first part applies. Finally, $T$ is projective by \cite[Theorem 4.1]{BDET}, hence so is $S$.
\end{proof}

\begin{rem}\label{rem:finite_fibers}
The hypothesis of Corollary \ref{cor:maps} can be read off directly on $S$.

Indeed, if $f \colon X \to T$ contracts exactly the curves of $Z_X$, then it is constant on the fibers of $\pi$, and as in the proof of Corollary \ref{cor:functoriality} it factors as $f = \bar f \circ \pi$ with $\bar f \colon S \to T$ holomorphic.

The fibers of $\bar f$ are finite: for $t \in T$, the set $f^{-1}(t)$ is a proper analytic subset of $X$, since $f$ is not constant, and its one-dimensional irreducible components are curves contracted by $f$, hence contained in $Z_X$; therefore $\bar f^{-1}(t) = \pi(f^{-1}(t))$ is a finite set.

Conversely, if $g \colon S \to T$ is a holomorphic map with finite fibers, then $g \circ \pi$ contracts exactly the curves of $\mathrm{Exc}(\pi) = Z_X$.

Thus the first part of Corollary \ref{cor:maps} says that a K\"ahler hyperbolic model which admits a holomorphic map with finite fibers to a K\"ahler space is a K\"ahler space, and that it is projective if the target is projective.

In this form, the statement about the K\"ahler property is a special case of a general result of V\^aj\^aitu \cite[Theorem 1]{Vajaitu}: if $h \colon V \to W$ is a holomorphic map with discrete fibers between reduced complex spaces with countable topology, and $W$ is a K\"ahler space, then $V$ is a K\"ahler space, too. Here K\"ahler spaces are understood as at the beginning of this section, and no compactness or normality assumption is needed.

The proof given above yields however more precise information, namely that the class of $f^* \omega_T$ itself belongs to $\mathcal{C}_S \cap \ker \Phi$.
\end{rem}

\begin{rem}[Semiample hyperbolic classes]\label{rem:trusiani}
The following question was raised by Antonio Trusiani. Let $L$ be a big line bundle on a compact K\"ahler manifold $X$. Suppose that $L$ is \emph{semiample}, \textsl{i.e.} some positive multiple of $L$ is globally generated, and that $c_1(L)$ is a hyperbolic class. How is $\mathrm{Null}(c_1(L))$ related to the degeneracy set $Z_X$ and, for surfaces, how is the image of the map defined by a multiple of $L$ related to the K\"ahler hyperbolic model?

Observe first that $c_1(L)$ is nef, big and hyperbolic, that is $c_1(L) \in \mathcal{W}_X$. In particular, $X$ is weakly K\"ahler hyperbolic and
$$ Z_X \subset \mathrm{Null}(c_1(L)), $$
by the very definition of the degeneracy set; this holds in any dimension.

From now on we restrict to surfaces. Let $S$ be a K\"ahler hyperbolic model with minimal resolution $\pi \colon X \to S$, and let $L$ be a line bundle on $X$ as above. Let
$$ \varphi \colon X \to Y $$
be the semiample fibration associated with $L$ (see the theorem on semiample fibrations in \cite{Lazarsfeld}). Thus $Y$ is a normal projective variety, $\varphi$ has connected fibers, there exist an integer $m > 0$ and an ample line bundle $H$ on $Y$ such that $mL = \varphi^* H$, and for every sufficiently large and divisible integer $k$ the morphism defined by $|kL|$ is $\varphi$ followed by an embedding of $Y$. Since $L$ is big, $Y$ is a surface and $\varphi$ is bimeromorphic.

An irreducible curve $C \subset X$ is contracted by $\varphi$ if and only if $L \cdot C = 0$, so that $\mathrm{Null}(c_1(L))$ is the union of the curves contracted by $\varphi$. In particular, $\varphi$ contracts every curve of $Z_X$: it is thus constant on the fibers of $\pi$ and, as in the proof of Corollary \ref{cor:functoriality}, it factors as $\varphi = \bar\varphi \circ \pi$, with $\bar\varphi \colon S \to Y$ holomorphic and bimeromorphic.

If $\mathrm{Null}(c_1(L)) = Z_X$, then $\varphi$ contracts exactly the curves of $Z_X$, and $S$ is projective by Corollary \ref{cor:maps}. In fact, $\bar\varphi$ has finite fibers by Remark \ref{rem:finite_fibers}, and it is therefore an isomorphism by Zariski's main theorem, $Y$ being normal: the K\"ahler hyperbolic model is the surface $Y$ itself. This is what happens in Example \ref{ex:toroidal} below, where one can take for $L$ the pullback of an ample line bundle on the Baily--Borel compactification.

If instead the inclusion $Z_X \subset \mathrm{Null}(c_1(L))$ is strict, then $\bar\varphi$ contracts the images in $S$ of the curves of $\mathrm{Null}(c_1(L))$ which are not contained in $Z_X$, and $Y$ is a further contraction of $S$. Example \ref{ex:strict} below shows that this can indeed happen, even if $X$ is K\"ahler hyperbolic.

Summing up, $S$ is projective if and only if $X$ carries a big and semiample line bundle $L$ such that $\mathrm{Null}(c_1(L)) = Z_X$: the argument above does not use the hyperbolicity of $c_1(L)$, and conversely one can take the pullback of an ample line bundle on $S$. What we do not know is whether, when $S$ is projective, such an $L$ can be chosen with $c_1(L)$ hyperbolic.
\end{rem}

\begin{ex}[A null locus larger than the degeneracy set]\label{ex:strict}
Let $C_1$, $C_2$, $C_3$ be smooth curves of genus at least two, let $P = C_1 \times C_2 \times C_3$, and let $F = \{(a,b)\} \times C_3$ be a fiber of the projection $p_{12} \colon P \to C_1 \times C_2$.

Fix a projective embedding of $P$, and let $X \subset P$ be a general hypersurface section of sufficiently large degree containing $F$.

Then $X$ is a smooth connected surface. Indeed, by \cite{KA}, if a smooth closed subvariety $W$ of a smooth projective variety $V$ satisfies
$$ 2 \dim W < \dim V, $$
then the general hypersurface section of $V$ of sufficiently large degree containing $W$ is smooth. Moreover, $X$ is connected because it is an ample divisor.

Let $\omega_i$ be a K\"ahler form of constant negative curvature on $C_i$, for $i = 1, 2, 3$; its pullback to the universal cover of $C_i$ has a bounded primitive. We keep the same notation for the pullback of $\omega_i$ to a product of which $C_i$ is a factor.

First, $X$ is K\"ahler hyperbolic, as is every closed submanifold of a K\"ahler hyperbolic manifold \cite[Remark 2.5]{BDET}: the restriction to $X$ of $\omega_1 + \omega_2 + \omega_3$ is a K\"ahler form, and its pullback to the universal cover of $X$ has a bounded primitive by \cite[Lemma 2.28]{BDET}. Therefore $Z_X = \emptyset$, and $X$ is its own K\"ahler hyperbolic model.

Second, the restriction $q \colon X \to C_1 \times C_2$ of $p_{12}$ is surjective and generically finite. Indeed, being an ample divisor, $X$ meets every fiber of $p_{12}$, and it contains only finitely many of them: otherwise $X$ would be of the form $D \times C_3$ for some curve $D \subset C_1 \times C_2$, and such a divisor is not ample, since it does not meet the general fiber of $p_{12}$.

Third, let $H$ be the line bundle on $C_1 \times C_2$ associated with the divisor $\{a\} \times C_2 + C_1 \times \{b\}$, and set $L := q^* H$. Then $H$ is ample, and $c_1(H)$ is the class of the K\"ahler form $\lambda_1 \omega_1 + \lambda_2 \omega_2$, where $\lambda_i^{-1} = \int_{C_i} \omega_i$. Hence $L$ is big, because $q$ is generically finite; moreover, $L$ is semiample, and $c_1(L)$ is hyperbolic, again by \cite[Lemma 2.28]{BDET}.

Finally, $\mathrm{Null}(c_1(L))$ is the union of the curves contracted by $q$, that is of the fibers of $p_{12}$ contained in $X$. Thus
$$ F \subset \mathrm{Null}(c_1(L)), \qquad \text{while} \qquad Z_X = \emptyset. $$

Observe that $F$ is a curve of genus at least two which is contracted by the map associated with a nef and big hyperbolic class, and yet it is not contained in $Z_X$: this is detected by the projection of $X$ to $C_3$, which is not constant on $F$, see Remark \ref{rem:detecting}. This should be compared with Proposition \ref{prop:genus_g}, where the image of $\pi_1(A) \to \pi_1(X)$ is trivial, whereas here $\pi_1(F) \to \pi_1(X)$ is injective, since the projection $X \to C_3$ restricts to an isomorphism $F \to C_3$.
\end{ex}

\subsection{Examples and open questions}\label{sec:examples}

\begin{ex}[Double covers]\label{ex:double_covers}
Let $Y$ be a K\"ahler hyperbolic surface (hence projective), $p \in Y$ a point, and $h \in \mathcal{O}_{Y,p}$ the germ of a reduced plane curve singularity. If $L$ is a sufficiently ample line bundle on $Y$, there exists a reduced curve $B_0 \in |2L|$ which is smooth outside $p$ and whose germ at $p$ is analytically equivalent to $\{h = 0\}$.

Indeed, since $h$ has an isolated singularity, it is finitely determined: if $k = \mu(h) + 1$, where
$$ \mu(h) = \dim_{\mathbb{C}} \mathbb{C}\{x, y\} \Big/ \Big( \frac{\partial h}{\partial x}, \frac{\partial h}{\partial y} \Big) $$
is the Milnor number of $h$, which is finite precisely because the singularity is isolated, then every germ with the same $k$-jet as $h$ is right equivalent to $h$, \textsl{i.e.} it is obtained from $h$ by a change of coordinates \cite[Chapter I, Theorem 2.23 and Corollary 2.24]{GLS}. Choose $L$ so ample that
$$ H^1(Y, \mathcal{O}_Y(2L) \otimes \mathfrak{m}_p^{k+1}) = 0 $$
and that the sheaf $\mathcal{O}_Y(2L) \otimes \mathfrak{m}_p^{k+1}$ is globally generated, which holds for $L$ sufficiently ample by Serre's theorems, $\mathfrak{m}_p^{k+1}$ being a fixed coherent sheaf of ideals. The vanishing of $H^1$ gives a section $s_0$ of $\mathcal{O}_Y(2L)$ whose $k$-jet at $p$, with respect to a local trivialization of $\mathcal{O}_Y(2L)$ and to local coordinates centered at $p$, is the $k$-jet of $h$; the global generation says that the linear subspace
$$ W := H^0(Y, \mathcal{O}_Y(2L) \otimes \mathfrak{m}_p^{k+1}) \subset H^0(Y, \mathcal{O}_Y(2L)) $$
of the sections vanishing to order at least $k+1$ at $p$ has base locus $\{p\}$.

For every $w \in W$ the section $s_0 + w$ has the same $k$-jet as $h$ at $p$, so that the germ at $p$ of the curve $\{s_0 + w = 0\}$ is analytically equivalent to $\{h = 0\}$. On the other hand, the base locus of the linear system spanned by $s_0$ and $W$ is contained in $\{p\}$, so that by Bertini's theorem its general member is smooth outside $p$; since a general member is of the form $\{\lambda s_0 + w = 0\}$ with $\lambda \ne 0$, and this is the curve $\{s_0 + w/\lambda = 0\}$, we may take $B_0 = \{s_0 + w = 0\}$ for a general $w \in W$. Such a curve is reduced, being smooth outside $p$ and reduced at $p$.

Let $S_0 \to Y$ be the double cover branched along $B_0$ defined by the line bundle $L$ \cite[Chapter I, Section 17]{BHPV}, \textsl{i.e.} the hypersurface $\{z^{\otimes 2} = q^* s\}$ of the total space $q \colon L \to Y$ of $L$, where $z$ is the tautological section of $q^* L$ and $s \in H^0(Y, \mathcal{O}_Y(2L))$ is a section vanishing on $B_0$: it is a normal surface, projective since it is finite over $Y$, whose unique singular point is the double point $z^2 = h(x,y)$ lying over $p$. Let $X \to S_0$ be the minimal resolution, with exceptional set $A$, and let $f \colon X \to Y$ be the composition. Then $X$ is weakly K\"ahler hyperbolic by \cite[Proposition 2.29]{BDET} and, as in the proof of Corollary \ref{cor:maps}, $Z_X \subset A$.

If every irreducible component of $A$ is a rational or an elliptic curve, then $Z_X = A$ and $S_0$ is a K\"ahler hyperbolic model. It is projective, in accordance with Corollaries \ref{cor:QGorenstein} and \ref{cor:maps}. This gives the following examples, in which the singularities of the first two are taken from Laufer's lists of minimally elliptic double points \cite[Tables 1 and 2]{LauferME}.
\begin{enumerate}
\item $h = x^3 + y^7$. The singularity is the minimally elliptic singularity $E_{12}$, and $A$ is a rational curve with one cusp and $A^2 = -1$ \cite[Table 1]{LauferME}: indeed, the minimal good resolution is star-shaped, with a central $(-1)$-curve meeting three disjoint smooth rational curves of self-intersection $-2$, $-3$ and $-7$, and $A$ is the image of the $(-7)$-curve after contracting successively the central curve, the $(-2)$-curve and the $(-3)$-curve (\textsl{cf.} \cite[Proposition 3.5]{LauferME}).

Here $p_g = 1$ by \cite[Theorem 3.10]{LauferME} and $b_1(A) = 0$, so that the singularity is degenerate, with $\dim_{\mathbb{R}} \mathrm{Im}(d) = 2$, although the dual graph of its normal crossing resolution is a tree of smooth rational curves.
\item $h = (y^2 + x^3)(x^2 + y^3)$. The singularity is again minimally elliptic, and it is a cusp singularity (of type $T_{2,5,5}$): the exceptional set is $A = A_1 \cup A_2$, where $A_1$ and $A_2$ are smooth rational curves of self-intersection $-3$ meeting transversely at two points \cite[Table 2]{LauferME}.

This can be seen directly: $B_0$ has two cuspidal branches at $p$, with distinct tangents; after blowing up $p$, with exceptional curve $E$, the strict transform of $B_0$ is smooth near $E$ and simply tangent to $E$ at two points. Since the multiplicity of $B_0$ at $p$ is even, the double cover branched along this strict transform is smooth near the preimage of $E$; this preimage splits into two components $A_1$ and $A_2$, each mapped isomorphically onto $E$ and meeting transversely at the two points lying over the points of tangency. This is the minimal resolution, and from $(A_1 + A_2)^2 = 2 E^2 = -2$, $A_1 \cdot A_2 = 2$ and $A_1^2 = A_2^2$ we get $A_i^2 = -3$.

Here $p_g = 1$, again by \cite[Theorem 3.10]{LauferME}, and $b_1(A) = 1$, so that the singularity is degenerate, with $\dim_{\mathbb{R}} \mathrm{Im}(d) = 1$. In particular, cycles of rational curves do occur in the degeneracy set of weakly K\"ahler hyperbolic surfaces. (Note that a cycle consisting purely of $(-2)$-curves cannot occur, its intersection matrix being only semi-definite.)
\item $h$ a homogeneous polynomial of degree $2g + 2$ with distinct roots, for an integer $g \ge 2$. In this case $A$ is a smooth curve of genus $g$, which is neither rational nor elliptic, so that the above argument does not apply.

Nevertheless $Z_X = A$, and $S_0$ is again a K\"ahler hyperbolic model, with a degenerate singularity and no cycles involved: this is the content of Proposition \ref{prop:genus_g} below.
\end{enumerate}
Thus degenerate singularities do occur on K\"ahler hyperbolic models, and Corollary \ref{cor:nondegenerate_kahler} is far from covering all cases; nevertheless, in these examples the K\"ahler property holds for a global reason.
\end{ex}

\begin{prop}\label{prop:genus_g}
Let $Y$ be a K\"ahler hyperbolic surface, $p \in Y$ a point, $g \ge 2$ an integer, and $h$ a homogeneous polynomial of degree $2g + 2$ in two variables with distinct roots. Let $B_0 \in |2L|$, $S_0$, $X$ and $A$ be as in Example \ref{ex:double_covers}. Then:
\begin{enumerate}
\item $A$ is a smooth hyperelliptic curve of genus $g$, and $A^2 = -2$;
\item the image of $\pi_1(A) \to \pi_1(X)$ is trivial;
\item $Z_X = A$, so that $S_0$ is the K\"ahler hyperbolic model of $X$, and it is projective;
\item the singular point of $S_0$ is degenerate: more precisely, $\dim_{\mathbb{R}} \mathrm{Im}(d) \ge 2(g-1) > 0$.
\end{enumerate}
In particular, for every $g \ge 2$ there exist smooth weakly K\"ahler hyperbolic surfaces whose degeneracy set is a smooth curve of genus $g$.
\end{prop}

\begin{proof}
Let $\sigma \colon Y' \to Y$ be the blow-up of $p$, with exceptional curve $E$.

(1) Since the germ of $B_0$ at $p$ is analytically equivalent to $\{h = 0\}$, the curve $B_0$ has at $p$ an ordinary point of multiplicity $2g + 2$, and its strict transform
$$ B' = \sigma^* B_0 - (2g+2) E \in |2(\sigma^* L - (g+1) E)| $$
is a smooth curve, which meets $E$ transversely at $2g + 2$ points.

The pullback to $Y'$ of the double cover $S_0 \to Y$ is locally defined by $z^2 = e^{2g+2} s'$, where $e$ and $s'$ are local equations of $E$ and $B'$ respectively. Its normalization, obtained by setting $z' = z / e^{g+1}$, is the double cover $\rho \colon X' \to Y'$ branched along $B'$ defined by the line bundle $\sigma^* L - (g+1) E$.

The surface $X'$ is smooth, since $B'$ is smooth, and the induced morphism $X' \to S_0$ is a resolution whose exceptional set is $\rho^{-1}(E)$, the double cover of $E \simeq \mathbb{P}^1$ branched at $2g + 2$ points, which is connected, since the cover is branched and of degree two. This is a smooth hyperelliptic curve of genus $g$: restricted to $E$, the above normalization is nothing but the classical construction of the hyperelliptic Riemann surface $w^2 = h(1, t)$, glued along the change of variables $u = 1/t$, $w' = w/t^{g+1}$, which the reader will recognize from \textsl{e.g.} \cite[Chapter III, Lemma 1.7]{Miranda}. In particular, $A$ is not a $(-1)$-curve: hence $X' = X$ is the minimal resolution of $S_0$, and $A = \rho^{-1}(E)$. Finally, $A = \rho^* E$, so that $A^2 = 2 E^2 = -2$.

(2) We first observe that $B'$ is an ample divisor on $Y'$. Indeed, in Example \ref{ex:double_covers} the line bundle $L$ is chosen in such a way that the sheaf $\mathcal{O}_Y(2L) \otimes \mathfrak{m}_p^{k+1}$ is globally generated, where $k + 1 = \mu(h) + 2 > 2g + 2$, since $\mu(h) = (2g+1)^2$. Hence the line bundle $M := 2 \sigma^* L - (k+1) E$ is globally generated on $Y'$, in particular nef, and
$$ B' \equiv t\, M + (1 - t)\, 2 \sigma^* L, \qquad t = \frac{2g+2}{k+1} \in (0,1). $$
This class has degree $2g + 2$ on $E$ and positive degree on every other irreducible curve $C$, since $M \cdot C \ge 0$ and $\sigma^* L \cdot C > 0$; moreover its self-intersection is at least $4 (1-t)^2 L^2 > 0$, since $M$ and $\sigma^* L$ are nef. By the Nakai--Moishezon criterion, $B'$ is ample.

Now $\rho \colon X \to Y'$ is a cyclic cover of degree two of a smooth projective surface, branched along the ample divisor $B'$. By a theorem of Cornalba \cite{Cornalba}, a cyclic cover of a smooth projective variety of dimension $n$ branched along an ample divisor induces an isomorphism on the homotopy groups $\pi_q$ for $q < n$. In particular,
$$ \rho_* \colon \pi_1(X) \to \pi_1(Y') $$
is an isomorphism.

Since $\rho|_A$ factors through $E \simeq \mathbb{P}^1$, the composition $\pi_1(A) \to \pi_1(X) \to \pi_1(Y')$ is trivial, and therefore so is $\pi_1(A) \to \pi_1(X)$.

(3) By (2) and \cite[Proposition 2.26]{BDET} we have $A \subset Z_X$, and $Z_X \subset A$ by Example \ref{ex:double_covers}; hence $Z_X = A$. Thus $S_0$, which is the contraction of $A$, is the K\"ahler hyperbolic model of $X$. It is projective, being finite over the projective surface $Y$.

(4) Since $A$ is a smooth curve, by Remark \ref{rem:obstruction_size} we have
$$ \dim_{\mathbb{R}} \mathrm{Im}(d) \ge 2\, h^1(A, N_A^{-1}) = 2\, h^0(A, K_A \otimes N_A). $$
Now $N_A^{-1} \simeq \mathfrak{g} := (\rho|_A)^* \mathcal{O}_E(1)$ is the line bundle of the $g^1_2$ of $A$, and $K_A \simeq \mathfrak{g}^{g-1}$, see \textsl{e.g.} \cite[Chapter VII, Proposition 2.2]{Miranda}. Moreover, since $\rho_* \mathcal{O}_A \simeq \mathcal{O}_E \oplus \mathcal{O}_E(-g-1)$ by \cite[Chapter I, Lemma 17.2]{BHPV}, we have
$$ h^0(A, \mathfrak{g}^j) = j + 1 \quad \text{for } 0 \le j \le g. $$
Hence $K_A \otimes N_A \simeq \mathfrak{g}^{g-2}$ has a space of sections of dimension $g - 1$.
\end{proof}

\begin{rem}\label{rem:exact_genus}
The inequality in Proposition \ref{prop:genus_g} (4) can be made precise. The singularity of $S_0$ is analytically equivalent to $z^2 = h(x,y)$, which is weighted homogeneous: it is thus a normal surface singularity with $\mathbb{C}^*$-action, whose minimal resolution has the smooth curve $A$ as exceptional set. In this situation, Pinkham's formula \cite[Theorem 5.7]{Pinkham} for the geometric genus reads
$$ p_g = \sum_{j \ge 0} h^1(A, N_A^{-j}). $$

With the notation of the proof of Proposition \ref{prop:genus_g} (4), by Serre duality we have $h^1(A, N_A^{-j}) = h^0(A, \mathfrak{g}^{g-1-j}) = g - j$ for $0 \le j \le g - 1$, while $h^1(A, N_A^{-j}) = 0$ for $j \ge g$. Therefore
$$ p_g = \sum_{j=0}^{g-1} (g - j) = \frac{g(g+1)}{2}, $$
and, since $b_1(A) = 2g$, Remark \ref{rem:obstruction_size} gives $\dim_{\mathbb{R}} \mathrm{Im}(d) = 2 p_g - b_1(A) = g(g-1)$. In particular, the inequality is an equality exactly for $g = 2$.
\end{rem}

\begin{rem}[Kobayashi hyperbolic, but not K\"ahler hyperbolic]\label{rem:kobayashi_not_KH}
In Proposition \ref{prop:genus_g} the degeneracy set $Z_X = A$ is a smooth curve of genus $g \ge 2$: it is itself a K\"ahler hyperbolic manifold, and it contains no rational or elliptic curve. Therefore $X$ contains no entire curves, and it is Kobayashi hyperbolic by \cite[Theorem 4.4]{BDET}, although it is not K\"ahler hyperbolic, since $Z_X \neq \emptyset$.
\end{rem}

\begin{ex}[Toroidal compactifications]\label{ex:toroidal}
Let $X = X_{\mathrm{tor}}$ be a smooth toroidal compactification of a ball quotient surface as in \cite[Section 5]{BCDT}. Then, up to replacing the lattice with a finite index subgroup, $X$ is weakly K\"ahler hyperbolic \cite[Theorem 5.1]{BCDT}, the boundary consists of disjoint elliptic curves, which are contained in $Z_X$, and the pullback of an ample class from the Baily--Borel compactification $X_{\mathrm{BB}}$ belongs to $\mathcal{W}_X$ and has the boundary as its null locus.

Therefore $Z_X$ is the boundary and $S = X_{\mathrm{BB}}$, which is projective with simple-elliptic singularities.
\end{ex}

\begin{quest}\label{quest:kahler}
Is every K\"ahler hyperbolic model a K\"ahler space? Equivalently, with the notation of Proposition \ref{prop:reformulation}, is it always true that $\mathcal{C}_S \cap \ker \Phi \ne \emptyset$?
\end{quest}

\begin{rem}\label{rem:open}
By Corollary \ref{cor:mixed}, a counterexample to Question \ref{quest:kahler} must have at least one singular point which is at the same time degenerate and non-$\mathbb{Q}$-Gorenstein. Moreover, by Corollary \ref{cor:maps} and Remark \ref{rem:finite_fibers}, it admits no holomorphic map with finite fibers to a K\"ahler space, for instance to a projective variety or to a compact K\"ahler hyperbolic manifold.

On the other hand, Example \ref{ex:nonkahler} shows that the question is meaningful: for contractions of negative definite configurations on arbitrary projective surfaces the answer can be negative.

We do not expect that a positive answer can be obtained by purely local considerations around $Z_X$. Indeed, the hyperbolic classes on $X$ depend only on $\pi_1(X)$, being pulled back from its classifying space \cite[Corollary 2.8]{BCDT}, whereas the obstruction spaces $\mathrm{Im}(d_\ell)$ and the map $\Phi$ depend on the complex structure of $U_\ell$, and not only on its topology.

Moreover, if the image of $\pi_1(Z_\ell) \to \pi_1(X)$ is finite, the boundedness condition is empty near $Z_\ell$, since a form which is exact on a neighborhood of the closure of a relatively compact open set has a bounded primitive on that set.

Any proof should therefore exploit the global geometry of $X$, as happens in Corollary \ref{cor:maps}.
\end{rem}

All the examples of K\"ahler hyperbolic models we are aware of are in fact projective, by Corollary \ref{cor:QGorenstein} or by Corollary \ref{cor:maps}.

\begin{quest}\label{quest:projective}
Is every K\"ahler hyperbolic model projective?
\end{quest}

A positive answer to Question \ref{quest:kahler} would not settle Question \ref{quest:projective}, since a normal compact Moishezon surface which is a K\"ahler space need not be projective, see Remark \ref{rem:flat}.

\bibliographystyle{amsalpha}
\bibliography{singularKahlerHyperbolicSurfaces-arXiv2}

\providecommand{\bysame}{\leavevmode\hbox to3em{\hrulefill}\thinspace}
\providecommand{\MR}{\relax\ifhmode\unskip\space\fi MR }
\providecommand{\MRhref}[2]{%
  \href{http://www.ams.org/mathscinet-getitem?mr=#1}{#2}
}
\providecommand{\href}[2]{#2}
\begin{thebibliography}{BCDT24}

\bibitem[AG62]{AG}
A.~Andreotti and H.~Grauert, \emph{Th{\'e}or{\`e}mes de finitude pour la
  cohomologie des espaces complexes}, Bull. Soc. Math. France \textbf{90}
  (1962), 193--259.

\bibitem[Art70]{Artin}
M.~Artin, \emph{Algebraization of formal moduli. {II}. {E}xistence of
  modifications}, Ann. of Math. (2) \textbf{91} (1970), 88--135.

\bibitem[BCDT24]{BCDT}
F.~Bei, B.~Claudon, S.~Diverio, and S.~Trapani, \emph{Weak {K}{\"a}hler
  hyperbolicity is birational}, to appear in Algebr. Geom., arXiv:2406.01734
  (the numbering we refer to is that of the arXiv version v2), 2024.

\bibitem[BDET24]{BDET}
F.~Bei, S.~Diverio, P.~Eyssidieux, and S.~Trapani, \emph{Weakly {K}{\"a}hler
  hyperbolic manifolds and the {G}reen--{G}riffiths--{L}ang conjecture}, J.
  reine angew. Math. \textbf{807} (2024), 257--297.

\bibitem[BHPV04]{BHPV}
W.~P. Barth, K.~Hulek, C.~A.~M. Peters, and A.~{Van de Ven}, \emph{Compact
  complex surfaces}, 2nd ed., Ergeb. Math. Grenzgeb. (3), vol.~4, Springer,
  Berlin, 2004.

\bibitem[BKS24]{BKS}
M.~Brunnbauer, D.~Kotschick, and L.~Sch{\"o}nlinner, \emph{On atoroidal and
  hyperbolic cohomology classes}, Topology Appl. \textbf{344} (2024), Paper No.
  108830.

\bibitem[Bou04]{Boucksom}
S.~Boucksom, \emph{Divisorial {Z}ariski decompositions on compact complex
  manifolds}, Ann. Sci. {\'E}c. Norm. Sup{\'e}r. (4) \textbf{37} (2004), no.~1,
  45--76.

\bibitem[Buc99]{Buchdahl}
N.~Buchdahl, \emph{On compact {K}{\"a}hler surfaces}, Ann. Inst. Fourier
  (Grenoble) \textbf{49} (1999), no.~1, 287--302.

\bibitem[Cor81]{Cornalba}
M.~Cornalba, \emph{Una osservazione sulla topologia dei rivestimenti ciclici di
  variet{\`a} algebriche}, Boll. Un. Mat. Ital. A (5) \textbf{18} (1981),
  323--328.

\bibitem[CT15]{CollinsTosatti}
T.~C. Collins and V.~Tosatti, \emph{K{\"a}hler currents and null loci}, Invent.
  Math. \textbf{202} (2015), no.~3, 1167--1198.

\bibitem[CY18]{CY}
B.-L. Chen and X.~Yang, \emph{Compact {K}{\"a}hler manifolds homotopic to
  negatively curved {R}iemannian manifolds}, Math. Ann. \textbf{370} (2018),
  no.~3--4, 1477--1489.

\bibitem[Dem12]{Demailly}
J.-P. Demailly, \emph{Complex analytic and differential geometry}, book
  manuscript available at
  \url{https://www-fourier.univ-grenoble-alpes.fr/~demailly/manuscripts/agbook.pdf},
  version of June 21, 2012.

\bibitem[Fay73]{Fay}
J.~D. Fay, \emph{Theta functions on {R}iemann surfaces}, Lecture Notes in
  Math., vol. 352, Springer, Berlin, 1973.

\bibitem[Fuj83]{Fujiki1983}
A.~Fujiki, \emph{K{\"a}hlerian normal complex surfaces}, T{\^o}hoku Math. J.
  \textbf{35} (1983), no.~1, 101--117.

\bibitem[GLS07]{GLS}
G.-M. Greuel, C.~Lossen, and E.~Shustin, \emph{Introduction to singularities
  and deformations}, Springer Monographs in Mathematics, Springer, Berlin,
  2007.

\bibitem[Gro91]{Gromov}
M.~Gromov, \emph{K{\"a}hler hyperbolicity and {$L_2$}-{H}odge theory}, J.
  Differential Geom. \textbf{33} (1991), no.~1, 263--292.

\bibitem[KA79]{KA}
S.~L. Kleiman and A.~B. Altman, \emph{Bertini theorems for hypersurface
  sections containing a subscheme}, Comm. Algebra \textbf{7} (1979), no.~8,
  775--790.

\bibitem[Kob98]{Kobayashi}
S.~Kobayashi, \emph{Hyperbolic complex spaces}, Grundlehren Math. Wiss., vol.
  318, Springer, Berlin, 1998.

\bibitem[Kol90]{Kollar}
J.~Koll{\'a}r, \emph{Projectivity of complete moduli}, J. Differential Geom.
  \textbf{32} (1990), no.~1, 235--268.

\bibitem[Lam99a]{LamariAIF}
A.~Lamari, \emph{Courants k{\"a}hl{\'e}riens et surfaces compactes}, Ann. Inst.
  Fourier (Grenoble) \textbf{49} (1999), no.~1, 263--285.

\bibitem[Lam99b]{Lamari}
\bysame, \emph{Le c{\^o}ne k{\"a}hl{\'e}rien d'une surface}, J. Math. Pures
  Appl. (9) \textbf{78} (1999), no.~3, 249--263.

\bibitem[Lau71]{LauferBook}
H.~B. Laufer, \emph{Normal two-dimensional singularities}, Ann. of Math. Stud.,
  vol.~71, Princeton University Press, 1971.

\bibitem[Lau77]{LauferME}
\bysame, \emph{On minimally elliptic singularities}, Amer. J. Math. \textbf{99}
  (1977), no.~6, 1257--1295.

\bibitem[Laz04]{Lazarsfeld}
R.~Lazarsfeld, \emph{Positivity in algebraic geometry. {I}. {C}lassical
  setting: line bundles and linear series}, Ergeb. Math. Grenzgeb. (3),
  vol.~48, Springer, Berlin, 2004.

\bibitem[Mir95]{Miranda}
R.~Miranda, \emph{Algebraic curves and {R}iemann surfaces}, Grad. Stud. Math.,
  vol.~5, American Mathematical Society, Providence, RI, 1995.

\bibitem[Mum61]{Mumford}
D.~Mumford, \emph{The topology of normal singularities of an algebraic surface
  and a criterion for simplicity}, Inst. Hautes {\'E}tudes Sci. Publ. Math.
  \textbf{9} (1961), 5--22.

\bibitem[Pin77]{Pinkham}
H.~Pinkham, \emph{Normal surface singularities with {$\mathbb{C}^*$} action},
  Math. Ann. \textbf{227} (1977), 183--193.

\bibitem[Siu69]{Siu}
Y.-T. Siu, \emph{Analytic sheaf cohomology groups of dimension {$n$} of
  {$n$}-dimensional complex spaces}, Trans. Amer. Math. Soc. \textbf{143}
  (1969), 77--94.

\bibitem[V{\^a}j96]{Vajaitu}
V.~V{\^a}j{\^a}itu, \emph{K{\"a}hlerianity of {$q$}-{S}tein spaces}, Arch.
  Math. (Basel) \textbf{66} (1996), no.~3, 250--257.

\end{thebibliography}

\end{document}